\documentclass[11pt]{article}

\usepackage{amsmath,amsthm,amssymb,mathtools}
\usepackage[mathscr]{euscript}
\usepackage{enumerate,graphicx,xcolor}
\usepackage{tikz}
\usetikzlibrary{arrows.meta,calc}
\definecolor{flowblue}{RGB}{38,100,156}
\definecolor{flowpurple}{RGB}{125,72,157}
\definecolor{flowgreen}{RGB}{30,125,88}
\allowdisplaybreaks[4]
\definecolor{darkgreen}{rgb}{0,0.75,0}
\definecolor{darkred}{rgb}{0.75,0,0}
\definecolor{darkmagenta}{rgb}{0.5,0,0.5}
\usepackage[colorlinks,citecolor=darkgreen,linkcolor=darkred,urlcolor=darkmagenta]{hyperref}
\newtheorem{theorem}{Theorem}[section]

\newtheorem{lemma}[theorem]{Lemma}
\newtheorem{proposition}[theorem]{Proposition}
\theoremstyle{definition}
\newtheorem{definition}[theorem]{Definition}
\newtheorem{remark}[theorem]{Remark}

\numberwithin{equation}{section}

\newcommand{\E}{\mathcal E}
\newcommand{\R}{\mathbb R}

\newcommand{\diver}{\operatorname{div}}

\newcommand{\norm}[1]{\left\|#1\right\|}

\title{Poincar\'e inequalities on generalized Sierpi\'nski carpets}
\author{Mathav Murugan\footnote{Research partially supported by an NSERC Discovery Grant (RGPIN-2024-06125) and the Canada Research Chairs Program (CRC-2023-00048).}}
  \date{\today}
\begin{document}
\maketitle
\begin{abstract}
We establish a scale-invariant $p$-Poincar\'e inequality for every $1<p<\infty$ on graph approximations of generalized Sierpi\'nski carpets in the sense of Barlow and Bass. As applications, we construct analogues of $W^{1,p}$-Sobolev spaces on generalized Sierpi\'nski carpets and establish their regularity, give a new proof of the theorem of Barlow and Bass on the existence of self-similar diffusions with sub-Gaussian heat kernel estimates, and extend results relating the attainment of Ahlfors regular conformal dimension to energy measures and Sobolev spaces.
\end{abstract}

\section{Introduction}
\label{s:intro}
The main result of this paper is a scale-invariant $p$-Poincar\'e inequality, for every $1<p<\infty$, on graph approximations of generalized Sierpi\'nski carpets (GSCs) in the sense of Barlow and Bass \cite{BB99}. Our proof is based on a new multiscale analysis of minimizing flows and their boundary measures, which allows us to remove the restriction on the range of $p$ in the approach of the author and Shimizu \cite{MS}. As a first application, building on the works \cite{Kig23,MS,Shi24}, we construct regular Sobolev spaces, self-similar $p$-energies and their associated energy measures on all GSCs and for the entire range $1<p<\infty$, addressing problems raised in \cite[Remark~8.24 and Problems~10.1--10.2]{MS} and \cite[Section~9]{AEB}. One motivation for this construction comes from the problem of attainment of the Ahlfors regular conformal dimension. As demonstrated in \cite{MS} for the standard Sierpi\'nski carpet, these Sobolev spaces and their energy measures provide an analytic framework for studying metrics and measures attaining the conformal dimension. We extend these results to all GSCs, establishing in particular that any measure attaining the Ahlfors regular conformal dimension is comparable to an energy measure associated with a self-similar $p$-energy at the critical exponent. As a further consequence of our discrete estimates, we establish $p$-conductive homogeneity in the sense of Kigami \cite{Kig23} for all GSCs and every $p\in(1,\infty)$ (Remark~\ref{rem:conductive-homogeneity}). In particular, our regularity result answers \cite[Section~6.3, Problem~1]{Kig23} affirmatively within the class of GSCs.

As a second application, we give a new analytic proof of the theorem of Barlow and Bass \cite{BB99} on the existence of self-similar diffusions with sub-Gaussian heat kernel estimates on GSCs. The analytic approach initiated by Kusuoka and Zhou \cite{KZ92} relies on certain regularity estimates for the approximating graphs, whose verification in their work uses probabilistic arguments and a restriction on the spectral dimension. Subsequent analytic constructions include those of Grigor'yan and Yang \cite{GY19}, Shimizu \cite{Shi24}, and the author and Shimizu \cite{MS}. Our work is motivated by the program outlined by Barlow \cite[Section~2]{Bar13} of separating the construction of the Dirichlet form from the establishment of its finer regularity properties. Combining our Poincar\'e inequality with the recent resolution of the resistance conjecture by Eriksson-Bique \cite{EB26}, we obtain a construction valid for all GSCs, without the dimensional restriction discussed in \cite[Section~1.3]{AEB}. This provides a conceptually different proof of the Barlow--Bass theorem, in which the carpet-specific analysis is confined to discrete energy and resistance estimates, while the heat kernel estimates follow from a general result on Dirichlet spaces. We expect this approach to be applicable to other families of fractals, a direction that the author intends to pursue in future work.

We now recall the definition of generalized Sierpi\'nski carpets, introduce their graph approximations, and state our main result.

\subsection{Generalized Sierpi\'nski carpets  and their approximating graphs}

Let $d,L\in\mathbb N$ with $d \ge 2,L\ge3$, let $Q=[0,1]^d$, and let $S \subset \{0,1,\ldots,L-1\}^d$ be non-empty. For $s\in S$, set $\psi_s(x)=L^{-1}(x+s)$, $x\in\mathbb R^d$. For a word $a=a_1\cdots a_n\in S^n$ define $\psi_a=\psi_{a_1}\circ\cdots\circ\psi_{a_n}$. We write $S^0=\{\emptyset\}$ and $\psi_\emptyset=\mathrm{id}$. The compact sets
\begin{equation}\label{e:precarpet}
 Q^{(n)}=\bigcup_{a\in S^n}\psi_a(Q),\qquad K=\bigcap_{n\ge0}Q^{(n)}
\end{equation}
are the pre-carpets and their limit, respectively. In particular $K$ is the unique nonempty compact set satisfying $K=\bigcup_{s\in S}\psi_s(K)$. The sets $K_a=\psi_a(K)$ are called the level-$n$ cells of $K$.
\begin{figure}[!htbp]
	\centering
	\includegraphics[width=0.31\textwidth]{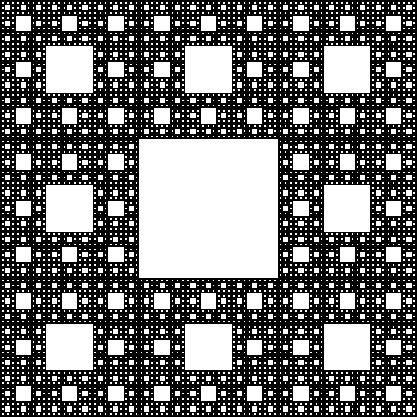}
	\hfill
	\includegraphics[width=0.31\textwidth]{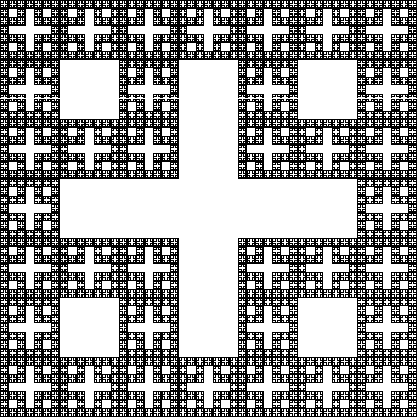}
	\hfill
	\includegraphics[width=0.31\textwidth]{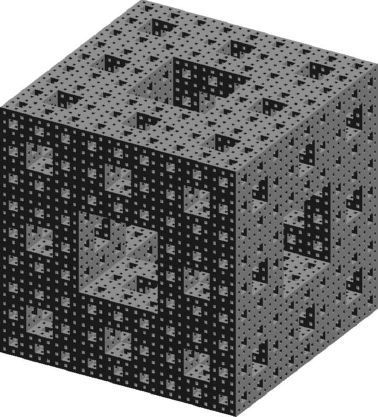}
	\caption{Examples of generalized Sierpi\'nski carpets: the standard Sierpi\'nski carpet (left), another planar carpet (middle), and a three-dimensional carpet (right).}
	\label{fig:gsc-examples}
\end{figure}
\begin{definition}[Generalized Sierpi\'nski carpet]
\label{d:gsc}
We call the set $K$ in \eqref{e:precarpet} a \emph{generalized Sierpi\'nski carpet} (GSC) if the following conditions hold:
\begin{enumerate}[(GSC1)]
\item (Symmetry) Every Euclidean isometry preserving $Q$ maps $Q^{(1)}$ onto itself.
\item (Connectedness) The set $Q^{(1)}$ is connected.
\item (Non-diagonality) For every $x,y\in S$ with $|x-y|_\infty=1$, there exists a sequence $x=x_0,x_1,\ldots,x_m=y$ in $S$ such that $m=|x-y|_1$ and $|x_j-x_{j-1}|_1=1$ for every $1\le j\le m$.
\item (Borders included) $[0,1]\times\{0\}^{d-1}\subset Q^{(1)}$.
\end{enumerate}
\end{definition}
The above definition is due to Barlow and Bass \cite{BB99}, with the non-diagonality condition strengthened in \cite[Remark~2.10]{BBKT}. We use the equivalent combinatorial formulation of non-diagonality due to Hino; see \cite[Theorem~2.4 and Proposition~2.5]{Kaj10}.

Throughout the paper we fix a generalized Sierpi\'nski carpet $K$ and write
$$M:=|S|, \quad d_f:=\log M/\log L.$$
Note that $d_f$ is the Hausdorff dimension of $K$.

We approximate $K$ by a sequence of simple undirected graphs $G_n=(V_n,E_n)$, $n\ge1$, with vertex sets
\begin{equation}\label{e:digits}
	V_n:=\left\{\sum_{a=1}^n L^{n-a}s_a:
	s_1,\ldots,s_n\in S\right\}\subset\mathbb Z^d
\end{equation}
and edge sets
\begin{equation}\label{e:defEn}
	E_n:=\bigl\{\{x,y\}:x,y\in V_n,\ |x-y|_1=1\bigr\}.
\end{equation}
Here $|\cdot|_1$ denotes the $\ell^1$-norm on $\mathbb R^d$. We write $d_{G_n}$ for the graph distance, with each edge of length one, and $B_{G_n}(x,r)=\{y\in V_n:d_{G_n}(x,y)<r\}$ for the open ball. For $n=0$, we set $V_0:= \{\mathbf{0}\}, E_0= \emptyset$.

\subsection{Graph energies and statement of the main result}

Throughout the paper, we fix $p\in(1,\infty)$ and write $q=p/(p-1)$ for its H\"older conjugate. For a nonempty set $A\subset V_n$ and a function $f:V_n\to\mathbb R$, define
\begin{equation}\label{e:energy}
 f_A:=\frac{1}{|A|}\sum_{x\in A}f(x),\qquad
 \mathcal{E}_A(f):=\sum_{\substack{\{x,y\}\in E_n\\x,y\in A}}|f(x)-f(y)|^p,\qquad \mathcal{E}_n(f):=\mathcal{E}_{V_n}(f).
\end{equation}
For $f\in\mathbb R^{V_n}$ and $H\subseteq E_n$, we define the energy of $f$ on $H$ by
\[
\mathcal{E}_H^{\rm edge}(f):=
\sum_{\{x,y\}\in H}|f(x)-f(y)|^p.
\]
For a nonempty set $A\subseteq V_n$, let $\mu_A$ denote the uniform probability measure on $A$, so that $\mu_A(f)=f_A$. We write $\mu_n:=\mu_{V_n}$.

All constants may depend on $S,L,d,p$ but not on levels, functions, or positions of cells. We write $\lesssim$ and $\asymp$ for inequalities and equivalence up to such constants.

For each $1 \le i \le d$, the two \textbf{faces} in direction $i$ are
\begin{equation}\label{e:faces}
 F_{n,i,-}:=\{x\in V_n:x_i=0\},\qquad
 F_{n,i,+}:=\{x\in V_n:x_i=L^n-1\}.
\end{equation}
Let $\mathcal F_n:= \{F_{n,i,-}, F_{n,i,+}: 1 \le i \le d\}$ be the collection of the $2d$   faces of $V_n$. For $n\ge1$ define   the opposite-face $p$-\textbf{capacity} $C_n$ and the corresponding \textbf{resistance} $R_n$ by
\begin{equation}\label{eq:cap}
 C_n=\min\{\mathcal{E}_n(u): u \in \mathbb{R}^{V_n}, u|_{F_{n,1,-}}=0,\ u|_{F_{n,1,+}}=1\},
 \qquad R_n=C_n^{-1}.
\end{equation}
We set $R_0:=1$. By the symmetry assumption (GSC1) and the invariance of $\E_n(u)$ under the map $u\mapsto 1-u$, for every $1\le i\le d$,
\begin{align*}
	C_n&=\min\{\E_n(u): u \in \mathbb{R}^{V_n}, u|_{F_{n,i,-}}=0,\
u|_{F_{n,i,+}}=1\}\\
&= \min\{\E_n(u): u \in \mathbb{R}^{V_n}, u|_{F_{n,i,-}}=1,\
u|_{F_{n,i,+}}=0\}.
\end{align*}
By the resistance estimate of Anttila and Eriksson-Bique \cite{AEB}, recalled in Proposition~\ref{prop:input} below, there exists $\rho=\rho(p)>0$ such that $R_n\asymp\rho^n$ uniformly in $n \in \mathbb{N}$. Define
\begin{equation}\label{eq:beta}
 \beta=d_w(p)=\frac{\log(M\rho)}{\log L}.
\end{equation}

\begin{theorem}
\label{thm:main}
For every GSC and every $1<p<\infty$ there exist $C,A\ge1$ such that, for every $n\ge1$ and $f:V_n\to\R$,
\begin{equation}\label{eq:global}
 M^{-n}\sum_{x\in V_n}|f(x)-f_{V_n}|^p\le C R_n\mathcal{E}_n(f).
\end{equation}
Moreover, writing $B(x,r)=B_{G_n}(x,r)$, we have
\begin{equation}\label{eq:local}
	\sum_{y\in B(x,r)}|f(y)-f_{B(x,r)}|^p
	\le C r^\beta\mathcal{E}_{B(x,Ar)}(f) \quad \mbox{for all $n\ge1$, $f\in\mathbb R^{V_n}$, $x\in V_n$ and $r\ge1$.}
\end{equation}

\end{theorem}
\subsection{Motivation and ideas of the proof}

The comparison of resistance and Poincar\'e constants on approximating graphs plays an important role in the construction and analysis of self-similar Dirichlet forms \cite{KZ92,BBKT,CQ24} and, more generally, of self-similar $p$-energies \cite{Kig23,Shi24,MS,AEBS}. In the  case $p=2$, the estimates in Theorem~\ref{thm:main} can be obtained from the theory of Brownian motion on generalized Sierpi\'nski carpets developed by Barlow and Bass \cite{BB99}. Using modulus estimates, the author and Shimizu \cite{MS} established the corresponding Poincar\'e inequalities on the standard Sierpi\'nski carpet for every $p\in(1,\infty)$. However, when applied to a general GSC, the approach in \cite{MS} requires the restriction $d_f-d_w(p)<1$ (see \cite[Theorem~4.2 and Remark~8.24]{MS}), which is satisfied for sufficiently large $p$ but not necessarily for all $p\in(1,\infty)$. The novelty of Theorem~\ref{thm:main} is that it applies to \emph{all GSCs and to the entire range} $1<p<\infty$.

Our approach is inspired by the works of Kusuoka and Zhou \cite{KZ92} and Anttila, Eriksson-Bique and Shimizu \cite{AEBS}. The method of Kusuoka and Zhou is based on controlling differences between volume averages over neighboring cells, which may be viewed as a bulk-to-bulk disparity estimate. On the other hand, the flow-based approach of \cite{AEBS} may be viewed as controlling a face-to-face disparity, where the probability measures on the faces arise from the divergence of minimizing flows between opposite faces. We introduce a quantity intermediate between these two, the \emph{bulk-to-face disparity constant} $T_n$ (see \eqref{eq:T}), which quantifies the extent to which the difference between the volume average of a function over a cell and its boundary average, taken with respect to the divergence measure of a minimizing flow, can be controlled by its $p$-energy on the cell. The constant is normalized by the resistance scale $R_n^{1/p}$ so that its uniform boundedness yields an estimate valid at all scales. This choice allows us to retain the volume averages of Kusuoka and Zhou while exploiting the replacement-flow construction of Anttila and Eriksson-Bique \cite{AEB} to compare boundary averages.

The two approaches described above have different limitations. The method of Kusuoka and Zhou, as developed for general $p$ by Kigami \cite[Theorem~3.33]{Kig23}, allows one to deduce uniform bounds on the neighbor disparity constants from conductance estimates when $p$ is strictly greater than the Ahlfors regular conformal dimension. On the other hand, the approach of \cite{AEBS} relies on an exact multiplicative structure of the minimizing flows across scales (see \cite[Corollary~4.17 and Lemma~4.26]{AEBS}). Neither of these arguments is directly applicable to all GSCs for the entire range $p\in(1,\infty)$.

The principal difficulty in carrying out a multiscale analysis of $T_n$ is the absence of an exact multiplicative structure for the minimizing flows across scales. This obstruction arises even for $p=2$ on the standard Sierpi\'nski carpet, as illustrated in Figure~\ref{fig:three-flows}. To overcome this difficulty, we use reflections and the comparison principle to establish geometric decay of the capacitary potentials near the boundary (Lemma~\ref{lem:slab}). This yields a corresponding decay estimate for the energy of the minimizing flows (Lemma~\ref{lem:energydecay}), which, together with suitable cutoff functions (Lemma~\ref{lem:cutoff}), leads to a multiscale estimate on the distribution of their boundary divergence measures (Lemma~\ref{lem:mass}). We refer to Remark \ref{r:compatibility} for a more detailed comparison with earlier approaches.

The principal new ingredient in the proof is a telescoping argument involving volume averages at successive scales, which uses the boundary mass estimate to control the failure of exact multiplicativity. The resulting estimate \eqref{e:mismatch} serves as a quantitative substitute for exact multiplicativity and yields a contracting recursive estimate \eqref{eq:recurrence} for the bulk-to-face disparity constants. This establishes the uniform boundedness of $T_n$ in Theorem~\ref{thm:trace}. The Poincar\'e inequalities in Theorem~\ref{thm:main} then follow by comparing volume averages over neighboring cells and summing over scales (Lemmas~\ref{lem:neighbors} and~\ref{lem:prelim}).

\subsection{Applications}
Theorem~\ref{thm:main} provides the main ingredient for extending the construction of Sobolev spaces of the author and Shimizu \cite{MS} from the standard Sierpi\'nski carpet to all GSCs and to every $p\in(1,\infty)$. We construct analogues of the classical $W^{1,p}$-Sobolev spaces (Theorem~\ref{thm:sobolev}), establish their regularity (Theorem~\ref{thm:regularity}), and construct self-similar $p$-energies (Theorem~\ref{thm:self-similar-energy}) and their associated energy measures. We also establish continuum versions of the Poincar\'e inequality and capacity upper bound in terms of these energy measures (Theorem~\ref{thm:continuum-pi-cap}).

In the case $p=2$, these results, combined with the recent resolution of the resistance conjecture by Eriksson-Bique \cite{EB26}, yield a new analytic proof of the theorem of Barlow and Bass \cite{BB99} on the existence of self-similar diffusions with sub-Gaussian heat kernel estimates on GSCs (Theorem~\ref{thm:dirichlet-form}). Finally, as a consequence of Theorem~\ref{thm:continuum-pi-cap}, we extend the results of \cite[Theorem~1.7]{MS} relating the attainment of Ahlfors regular conformal dimension to Sobolev spaces and energy measures (Remark \ref{r:conseq-gsc}).
\section{Resistance scaling and compatible flows}
\label{sec:inputs}

In this section, we recall the resistance scaling estimates of Anttila and Eriksson-Bique \cite{AEB} and the classical folding argument of Barlow and Bass \cite{BB90} for constructing flows between different faces of a cell. These results provide the building blocks for the multiscale flow construction used in the proof of the Poincar\'e inequality.

To develop a multiscale description of $G_n$, we  decompose it into translated copies of $G_{n-j}$ indexed by the vertices of $G_j$, for $0\le j\le n$. For $0\leq j\leq n$ and $w\in V_j$, define
\begin{equation}\label{e:blocks}
	Q_w:=L^{n-j}w+V_{n-j}\subset V_n.
\end{equation}
We call $Q_w$ a \textbf{level-$j$ cell} of $G_n$. Writing $m=n-j$, we define the translation map
\begin{equation}\label{e:def-tau-w}
	\tau_w:V_m\to Q_w,\qquad \tau_w(z):=L^mw+z.
\end{equation}
Clearly, $\tau_w$ is a graph isomorphism from $G_m$ onto the induced subgraph on $Q_w$. We suppress the dependence of $Q_w$ and $\tau_w$ on $n$ in the notation. For $s\in S$ and $j<n$, we write $ws:=Lw+s\in V_{j+1}$.

For $m\ge1$ and $1\le i\le d$, let $\sigma_{m,i}:V_m\to V_m$ denote the reflection in the hyperplane $x_i=(L^m-1)/2$, given by
\begin{equation}\label{e:reflection}
	\sigma_{m,i}(z) :=z+(L^m-1-2z_i)e_i, \qquad z\in V_m,
\end{equation}
where $e_i \in \mathbb{R}^d$ is the $i$th coordinate unit vector. By the symmetry assumption (GSC1), $\sigma_{m,i}$ is a graph automorphism of $G_m$.

\begin{lemma}[Multiscale decomposition of $G_n$; cf.\ {\cite[Lemma~3.6]{AEB}}]
\label{l:interfaces}
For $0\le j\le n$, the collection of level-$j$ cells 	$\{Q_w:w\in V_j\}$ is a partition of $V_n$, with 	$|Q_w|=M^{n-j}$ for every $w\in V_j$. For distinct $w,w'\in V_j$, there exists an edge of $G_n$ joining $Q_w$ and $Q_{w'}$ if and only if 	$\{w,w'\}\in E_j$. More precisely, if $m=n-j\ge1$ and $w'=w+e_i$ for some $1\le i\le d$, then the edges of $G_n$ joining $Q_w$ and $Q_{w'}$ are exactly
\begin{equation}\label{e:interface}
		\left\{L^mw+z,L^mw'+\sigma_{m,i}(z)\right\},
		\qquad z\in F_{m,i,+}.
	\end{equation}
Moreover, $G_n$ is connected for every $n\in \mathbb{N}$.
\end{lemma}
\begin{proof}
The partition and cardinality claims follow immediately from \eqref{e:digits} and \eqref{e:blocks}. The case $j=n$ is trivial, so assume $m=n-j\ge1$. If $x=L^mw+z$ and $y=L^mw'+z'$ belong to distinct level-$j$ cells and $y-x=e_i$, then necessarily $w'=w+e_i$ and $z'=\sigma_{m,i}(z)$ with $z\in F_{m,i,+}$. Conversely, every pair of vertices in \eqref{e:interface} defines an edge of $G_n$. Since $F_{m,i,+}$ is nonempty, this establishes both the adjacency equivalence and \eqref{e:interface}. Finally, since $G_0$ and $G_1$ are connected, induction with $j=1$ yields the connectivity of $G_n$ for every $n\ge0$.
\end{proof}
\subsection{Potentials, flows and duality on finite graphs}

For a finite (simple, undirected) graph $G=(V,E)$, a \textbf{flow} is a function $J:V\times V\to\mathbb R$ satisfying
\[
J(y,x)=-J(x,y),\qquad x,y\in V,
\]
and $J(x,y)=0$ whenever $\{x,y\}\notin E$. The \textbf{divergence} $\operatorname{div}J: V \to \mathbb{R}$ of a flow $J$ is defined by $\operatorname{div}J(x):=\sum_{y\in V}J(x,y)$ for all  $x\in V$. For disjoint nonempty sets $A,B\subset V$, a \textbf{unit flow from $A$ to $B$} is a flow $J$ satisfying
\[
\operatorname{div}J\ge0 \text{ on } A,\quad \operatorname{div}J\le0 \text{ on } B,\quad \operatorname{div}J=0 \text{ on } V\setminus(A\cup B), \quad \sum_{x\in A}\operatorname{div}J(x)=1.
\]
By antisymmetry of $J$, we have $\sum_{x\in V}\operatorname{div}J(x)=0$, and hence $\sum_{x\in B}\operatorname{div}J(x)=-1$. The integration-by-parts formula (with arbitrary orientation of each undirected edge) is
\begin{equation}\label{eq:ibp}
 \sum_{x\in V} f(x)\diver J(x)=\sum_{\{x,y\}\in E}J(x,y)(f(x)-f(y)).
\end{equation}
For a flow $J: V \times V \to \mathbb{R}$ and $q \in (1,\infty)$, we define its $q$-norm as
\[
 \norm{J}_q=\Big(\sum_{\{x,y\}\in E}|J(x,y)|^q\Big)^{1/q}.
 \]

A function  $u:V\to\R$ is said to be \emph{$p$-harmonic} on $D\subseteq V$ if
\[
 \sum_{y:\{x,y\}\in E}\Phi_p(u(x)-u(y))=0,
 \qquad x\in D,
 \]
where $\Phi_p(t):=|t|^{p-2}t$ for $t\ne0$ and $\Phi_p(0):=0$. We recall the following variational characterization of $p$-harmonic functions, which follows from convexity of the energy and the Euler--Lagrange equation (cf.\ \cite[Theorems~3.2 and~3.5]{HS97}): a function $u\in\R^V$ is $p$-harmonic on $V\setminus A$ if and only if
\[
\E_G(u)=\min\{\E_G(v):v\in\R^V,\ v|_A=u|_A\}.
\]
If $A$ intersects every connected component of $G$, then for any prescribed boundary values on $A$, the minimizer exists and is unique. See also \cite[Theorems~3.5 and~3.11]{HS97}.

For later use, we recall the comparison principle for $p$-harmonic functions.
\begin{lemma}[Comparison principle; cf.\ {\cite[Theorem~3.14]{HS97}}]
\label{l:comparison}
Let $G=(V,E)$ be a finite graph, let $p>1$, and let 	$A\subset V$ intersect every connected component of $G$. Suppose that $u,v:V\to\mathbb R$ are $p$-harmonic on $V\setminus A$. If $u\le v$ on $A$, then $u\le v$ on $V$.
\end{lemma}

Let $u_n$ be the minimizer in \eqref{eq:cap}, which exists and is unique since $G_n$ is connected by Lemma~\ref{l:interfaces}. By the variational characterization of $p$-harmonic functions, $u_n$ is $p$-harmonic on $V_n\setminus(F_{n,1,-}\cup F_{n,1,+})$, and the comparison principle (Lemma~\ref{l:comparison}) gives $0\le u_n\le1$.

Define a flow $J_n:V_n \times V_n \to \mathbb{R}$ on $G_n$ by $J(x,y)=0$ if $\{x,y\} \notin E_n$ and
\begin{equation}\label{eq:current}
	J_n(x,y):=C_n^{-1}\Phi_p(u_n(y)-u_n(x)),
	\quad \mbox{if $\{x,y\}\in E_n$}.
\end{equation}
By the $p$-harmonicity of $u_n$, the divergence of $J_n$ vanishes on $V_n\setminus(F_{n,1,-}\cup F_{n,1,+})$. Since $0\le u_n\le1$, we have $\diver J_n\ge0$ on $F_{n,1,-}$ and $\diver J_n\le0$ on $F_{n,1,+}$. Setting $f=u_n$ in \eqref{eq:ibp}, we obtain
\begin{equation}\label{e:unit}
	\sum_{x\in F_{n,1,+}}\diver J_n(x)
	=-C_n^{-1}\E_n(u_n)=-1.
\end{equation}
Since $\sum_{x\in V_n}\diver J_n(x)=0$, it follows that $J_n$ is a unit flow from $F_{n,1,-}$ to $F_{n,1,+}$. Moreover, since $(p-1)q=p$, we have
\begin{equation}\label{eq:flowenergy}
	\norm{J_n}_q^q
	=C_n^{-q}\E_n(u_n)
	=C_n^{1-q}=R_n^{q/p}.
\end{equation}

Conversely, for any unit flow $J$ from $F_{n,1,-}$ to $F_{n,1,+}$, \eqref{eq:ibp} and H\"older's inequality yield
\[
1\le\norm{J}_q\E_n(u_n)^{1/p}
=\norm{J}_q R_n^{-1/p}.
\]
Thus $J_n$ minimizes the $\ell^q$-norm among unit flows from $F_{n,1,-}$ to $F_{n,1,+}$. The minimizer is unique by strict convexity of $\norm{\cdot}_q^q$ and convexity of the set of unit flows. For each $1\le i\le d$, let $J_{n,i}$ denote the minimizing unit flow from $F_{n,i,-}$ to $F_{n,i,+}$. For each face $F=F_{n,i,\pm}$, define the probability measure $\theta_{n,F}$ on $V_n$ by
\begin{equation}\label{e:theta}
	\theta_{n,F}(x):=\mathbf{1}_F(x)|\diver J_{n,i}(x)|,
	\qquad x\in V_n.
\end{equation}
The preceding construction illustrates the duality between flows and the $p$-energy. For later use, we record a variant of the duality between flows and the $p$-energy, in which the divergence of the flow is prescribed. The following flow--energy duality is a special case of \cite[Corollary~16.3.1]{Roc70}. We include a short proof based on the Hahn--Banach theorem for completeness.
\begin{lemma}[Flow--energy duality]
\label{lem:flow-duality}
Let $G=(V,E)$ be a finite connected graph, let $p>1$, 	and let $q=p/(p-1)$. For every signed measure $\nu$ 	on $V$ with $\nu(V)=0$, we have
\begin{equation}\label{eq:flow-duality}
		\min_{\diver J=\nu}\norm{J}_q
		=
		\sup_{\mathcal{E}_V(f)\le1}|\nu(f)|,
	\end{equation}
where the minimum is taken over all flows on $G$. In particular, for every signed measure $\nu$ on $V$ with $\nu(V)=0$, there exists a flow $J$ on $G$ with $\diver J=\nu$.
\end{lemma}

\begin{proof}
By \eqref{eq:ibp} and H\"older's inequality, any flow $J$ with $\diver J=\nu$ satisfies
\[
|\nu(f)|
\le \norm{J}_q\mathcal{E}_V(f)^{1/p},
\quad \mbox{for all $f\in\mathbb{R}^V.$}
\]
Taking the supremum over all $f\in\mathbb{R}^V$ with $\mathcal{E}_V(f)\le1$ and then the infimum over all flows $J$ with $\diver J=\nu$ yields
\[
\min_{\diver J=\nu}\norm{J}_q
\ge
\sup_{\mathcal{E}_V(f)\le1}|\nu(f)|,
\]
which proves one inequality in \eqref{eq:flow-duality}.

For the reverse inequality, choose an arbitrary orientation $\vec E$ of $E$ and define the gradient operator $\nabla:\R^V\to\ell^p(\vec E)$ by
\[
	\nabla f(x,y)=f(x)-f(y),
	\qquad (x,y)\in\vec E.
	\]
Since $G$ is connected, $\nabla f=\nabla g$ implies that $f-g$ is constant on $V$. As $\nu(V)=0$, this implies $\nu(f)=\nu(g)$. Hence the linear functional
\[
	\Lambda:\operatorname{ran}(\nabla)\to\mathbb R,
	\qquad \Lambda(\nabla f):=\nu(f),
	\]
is well-defined on the linear subspace $\operatorname{ran}(\nabla)$ of $\ell^p(\vec{E})$, where $\operatorname{ran}(\nabla)$  denotes the range of $\nabla$. Since $\norm{\nabla f}_{\ell^p(E)} =\mathcal{E}_V(f)^{1/p}$, the operator norm of ${\Lambda}$ is given by
\[
	\norm{\Lambda}
	=\sup_{\mathcal{E}_V(f)\le1}|\nu(f)|.
	\]
By the Hahn--Banach extension theorem and $\ell^p$--$\ell^q$ duality, there exists $J\in\ell^q(\vec E)$ such that
\[
	\norm{J}_q=\norm{\Lambda},\qquad
	\nu(f)=\sum_{(x,y)\in\vec E}
	J(x,y)(f(x)-f(y)),\quad f\in\R^V.
	\]
Extending $J$ antisymmetrically to $V\times V$ and setting it equal to zero off the edges, we obtain a flow on $G$. By \eqref{eq:ibp}, $\diver J=\nu$, which proves the reverse inequality and the attainment of the minimum.
\end{proof}

\subsection{Resistance and flow estimates}
In the case $p=2$, the resistance scaling estimate and the construction of compatible flows go back to the seminal work of Barlow and Bass \cite{BB90} (see also the earlier announcement \cite{BBS90}).  These resistance estimates were extended to higher-dimensional carpets by McGillivray \cite{McG02}. For general $p$, Bourdon and Kleiner \cite{BK13} obtained analogous scaling estimates for the combinatorial modulus on the planar Sierpi\'nski carpet, while Kwapisz \cite{Kwa20} extended the resistance and flow methods of Barlow and Bass to the nonlinear setting. More recently, Anttila and Eriksson-Bique \cite{AEB} developed these methods in the more general framework of iterated graph systems. The following proposition collects the consequences of their results needed in this paper.
\begin{proposition}[Resistance scaling and compatible flows; cf.\ {\cite[Theorems~8.1 and~5.12]{AEB}}]
\label{prop:input}
There exist $c,C,\rho>0$ such that
\begin{equation}\label{eq:scale}
		c\rho^n\le R_n\le C\rho^n,\qquad n\ge0.
	\end{equation}
For every $n\ge1$ and every pair of faces $F,F'\in\mathcal F_n$, there exists a flow $J_{F,F'}$ 	on $G_n$ such that
\begin{equation}\label{eq:basis}
		\diver J_{F,F'}=\theta_{n,F}-\theta_{n,F'}, \quad \norm{J_{F,F'}}_q\lesssim R_n^{1/p}.
	\end{equation}
Moreover, for every direction $1\le i\le d$,
\begin{equation}\label{eq:face-reflection}
		(\sigma_{n,i})_\#\theta_{n,F_{n,i,-}}
		=\theta_{n,F_{n,i,+}},
	\end{equation}
and for every $F\in\mathcal F_n$,
\begin{equation}\label{eq:face-lq}
		\norm{\theta_{n,F}}_{\ell^q(F)}\lesssim R_n^{1/p}.
	\end{equation}
\end{proposition}
\begin{proof}
By Lemma~\ref{l:interfaces}, the graphs $G_n$ are the replacement graphs of a symmetric hypercubic iterated graph system in the sense of \cite[Definition~4.3 and Remark~4.4]{AEB}, with parameters $L_*=L$ and $K=1$. Hence, by \cite[Proposition~7.4, Theorem~8.1 and Proposition~8.6]{AEB}, there exists $a>0$ such that
\[
	\operatorname{Mod}_p(\mathcal P_n)\asymp a^n,
	\qquad n\ge1,
	\]
where $\mathcal P_n$ is the family of paths in $G_n$ joining $F_{n,1,-}$ to $F_{n,1,+}$ and $\operatorname{Mod}_p$ denotes the discrete $p$-modulus of \cite[Definition~2.5]{AEB}. By \cite[Proposition~2.7]{AEB} and \eqref{eq:flowenergy},
\[
	\operatorname{Mod}_p(\mathcal P_n)
	\asymp (R_n^{q/p})^{1-p}=R_n^{-1}.
	\]
This proves \eqref{eq:scale} with $\rho=a^{-1}$.

By uniqueness of the minimizing unit flows,
\begin{equation}\label{e:theta-equivariance}
		\tau_\#\theta_{n,F}=\theta_{n,\tau(F)}
	\end{equation}
for every automorphism $\tau$ of $G_n$ induced by a coordinate permutation or reflection. In particular, this gives \eqref{eq:face-reflection}.

The flows in \eqref{eq:basis} are obtained by restricting the flow basis constructed in the proof of \cite[Theorem~5.12]{AEB} to $G_n$. Indeed, the compatibility condition (FB2) in \cite[Definition~5.1]{AEB}, together with the choice of the minimizing opposite-face flows in that construction, ensures that the restricted flows have divergence $\theta_{n,F}-\theta_{n,F'}$. The norm estimate follows from \cite[Theorem~5.12]{AEB} and \eqref{eq:flowenergy}. For $F=F'$, we simply take $J_{F,F'}=0$.

Finally, let $J$ be the minimizing unit flow from $F$ to its opposite face. By \eqref{e:theta}, H\"older's inequality and the bound $2d$ on the vertex degrees,
\[
	\norm{\theta_{n,F}}_{\ell^q(F)}^q
	\le (2d)^{q-1}
	\sum_{x\in F}\sum_{y\in V_n}|J(x,y)|^q
	\le 2(2d)^{q-1}R_n^{q/p}.
	\]
This proves \eqref{eq:face-lq}.
\end{proof}

\begin{remark}
Using the test function $v_n:V_n\to\mathbb R$ given by $v_n(x):=x_1/(L^n-1)$ in \eqref{eq:cap}, we obtain
\[
\rho^{-n}\asymp C_n
\le \mathcal{E}_n(v_n)
\lesssim M^n L^{-pn},\qquad n\ge1.
\]
Taking $n$-th roots and letting $n\to\infty$ yields
\begin{equation}\label{eq:strict}
	M\rho\ge L^p>1,\qquad
	\beta:=\frac{\log(M\rho)}{\log L}\ge p.
\end{equation}
\end{remark}

\subsection{Boundary decay of crossing potentials and currents}
\label{sec:decay}

Combining the local reflection symmetries of the carpet with the comparison principle, we obtain a quantitative decay estimate for the capacitary potential near its zero boundary face in Lemma~\ref{lem:slab}. This in turn yields an energy decay estimate for the associated unit flow in Lemma~\ref{lem:energydecay}.

By symmetry, it suffices to consider the face $F_{n,1,-}$. For $0\le j\le n$, define the \textbf{boundary slab}
\begin{equation}\label{e:slab}
	S_{n,j}:=\{x\in V_n:0\le x_1<L^{n-j}\}
	=\bigcup_{w\in V_j:\,w_1=0}Q_w.
\end{equation}
Thus $S_{n,j}$ is the union of the level-$j$ cells meeting $F_{n,1,-}$ and is endowed with the induced subgraph structure of $G_n$. The boundary slabs form a nested family
\[
V_n=S_{n,0}\supseteq S_{n,1}\supseteq\cdots
\supseteq S_{n,n}=F_{n,1,-}.
\]

\begin{lemma}[Boundary decay of the potential]
\label{lem:slab}
For the minimizing potential $u_n: V_n \to [0,1]$ in  \eqref{eq:cap},
\begin{equation}\label{eq:boundarydecay}
 \max_{S_{n,j}}u_n\le 2^{-j},\qquad 0\le j\le n.
\end{equation}
\end{lemma}
\begin{proof}
Fix $j<n$. By \eqref{e:slab}, Lemma~\ref{l:interfaces} and the symmetry assumption (GSC1), the reflection
\[
\sigma(x):=(L^{n-j}-1-x_1,x_2,\ldots,x_d)
\]
is a graph automorphism of $S_{n,j}$, and every connected component of $S_{n,j}$ meets both faces $x_1=0$ and $x_1=L^{n-j}-1$. Let $v:S_{n,j}\to\mathbb R$ minimize $\mathcal{E}_{S_{n,j}}$ subject to the boundary conditions $v(x)=0$ for $x\in S_{n,j}$ with $x_1=0$ and $v(x)=1$ for $x\in S_{n,j}$ with $x_1=L^{n-j}-1$. By the comparison principle (Lemma~\ref{l:comparison}), $0\le v\le1$. By symmetry and uniqueness of the minimizer,
\begin{equation}\label{e:slabsym}
	v\circ\sigma=1-v.
\end{equation}
We show that
\begin{equation}\label{e:half}
 v(x)\le\frac12\quad\text{for }x\in S_{n,j},\ x_1<(L^{n-j}-1)/2.
\end{equation}
Let $H:=\{x\in S_{n,j}:x_1<(L^{n-j}-1)/2\}$  and set
\[
D:=\{x\in H:v(x)>1/2\}.
\]
Suppose that $D$ is nonempty and let $\partial D$ denote the set of vertices in the slab outside $D$ that are adjacent to a vertex in $D$.

We claim that $v\le1/2$ on $\partial D$. For vertices in $\partial D\cap H$, this follows from the definition of $D$. If $L^{n-j}$ is odd, any vertex in $\partial D\setminus H$ belongs to the middle layer, on which $v=1/2$ by reflection symmetry. If $L^{n-j}$ is even, any edge crossing the middle joins a vertex to its reflected vertex. Hence, by reflection symmetry, $v(y)=1-v(x)<1/2$ whenever $x\in D$ and $y\in\partial D\setminus H$ are adjacent.

Consider the induced subgraph on $D\cup\partial D$. Every connected component of this subgraph meets $\partial D$, since every vertex in the slab can be joined by a path to the zero face. Since $D$ is disjoint from the two boundary faces of the slab,  the restriction of $v$ to the induced subgraph on $D\cup\partial D$ is $p$-harmonic on $D$. The comparison principle (Lemma~\ref{l:comparison}) applied to $v$ and the constant function $1/2$ yields $v\le1/2$ on $D$, a contradiction. Thus $D=\emptyset$, as desired.

Let $a_j=\max_{S_{n,j}}u_n$. Every edge of $G_n$ incident to a vertex $x\in S_{n,j}$ with $0<x_1<L^{n-j}-1$ has both endpoints in $S_{n,j}$. Hence the restriction of $u_n$ to the induced subgraph on $S_{n,j}$ is $p$-harmonic away from the two faces given by $x_1=0$ and $x_1=L^{n-j}-1$. Since $u_n\le a_jv$ on these two faces, the  comparison principle (Lemma \ref{l:comparison}) yields $u_n\le a_jv$ throughout $S_{n,j}$. Since $L\ge3$, every $x\in S_{n,j+1}$ satisfies $x_1\le L^{n-j-1}-1<(L^{n-j}-1)/2$. Thus, by \eqref{e:half}, we obtain $a_{j+1}\le a_j\max_{S_{n,j+1}}v\le a_j/2$. Iterating this inequality and using $a_0=1$ gives the desired estimate.
\end{proof}
The boundary decay of the capacitary potential yields a corresponding decay estimate for the energy of the minimizing flow near the boundary.
\begin{lemma}[Boundary current energy]
\label{lem:energydecay}
For the unit flow $J_n$ in \eqref{eq:current},
\begin{equation}\label{eq:edecay}
 \sum_{\{x,y\}\in E_n,\ x,y\in S_{n,j}}|J_n(x,y)|^q
 \le 2^{-j}R_n^{q/p},\qquad 0\le j\le n.
\end{equation}
\end{lemma}
\begin{proof}
For $0\le a\le1$, define $T_a(t)=\min(t,a)$ for $t\in[0,1]$. By \eqref{eq:current}, \eqref{eq:ibp} and the boundary divergences of $J_n$, we have
\begin{equation}\label{e:truncate}
		\sum_{\{x,y\}\in E_n}\Phi_p(u_n(x)-u_n(y)) (T_a(u_n(x))-T_a(u_n(y)))=-C_n\sum_{x\in V_n}T_a(u_n(x))\diver J_n(x) =aC_n.
\end{equation}
Each term on the left-hand side is nonnegative and equals $|u_n(x)-u_n(y)|^p$ if both $u_n(x)$ and $u_n(y)$ are at most $a$. Taking $a=2^{-j}$ and applying Lemma~\ref{lem:slab}, we obtain
\[
\sum_{\substack{\{x,y\}\in E_n\\x,y\in S_{n,j}}}
|u_n(x)-u_n(y)|^p\le 2^{-j}C_n.
\]
Therefore, by \eqref{eq:current} and $(p-1)q=p$,
\[
\sum_{\substack{\{x,y\}\in E_n\\x,y\in S_{n,j}}}
|J_n(x,y)|^q
\le 2^{-j}C_n^{1-q}
=2^{-j}R_n^{q/p}.
\]
\end{proof}

\subsection{A multiscale estimate on the boundary measure}
\label{sec:mass}

For $n\ge1$, $0\le j\le n$, and $F\in\mathcal F_n$, define
\begin{equation}\label{e:massdef}
	b_{n,j,F}(w):=\theta_{n,F}(Q_w),\qquad w\in V_j.
\end{equation}
Then $b_{n,j,F}$ is a probability measure on $V_j$ supported on $\{w\in V_j:Q_w\cap F\ne\varnothing\}$. In particular, $b_{n,0,F}=\delta_{\mathbf{0}}$ and $b_{n,n,F}=\theta_{n,F}$.

We recall a standard construction of cutoff functions for individual cells with energy controlled by the corresponding resistance scale.
\begin{lemma}[{cf.\ \cite[Lemma~4.13]{Shi24}}]
\label{lem:cutoff}
Let $1\le j<n$, $m=n-j$, and $w\in V_j$. There exists a function $\varphi_w:V_n\to[0,1]$ equal to one on $Q_w$ and zero outside
\[
	\bigcup_{\substack{v\in V_j\\ |v-w|_\infty\le1}} Q_v
	\]
such that
\begin{equation}\label{eq:cutoff}
		\mathcal E_n(\varphi_w)\le C_d R_m^{-1},
	\end{equation}
where $C_d$ depends only on $d$. Moreover, $\varphi_w(x)=\varphi_w(y)$ whenever $\{x,y\}\in E_n$ joins two distinct level-$j$ cells.
\end{lemma}

\begin{proof}
We use the construction in the proof of \cite[Lemma~4.13]{Shi24}, taking the opposite-face capacitary potential on $G_m$. The same reflection and unfolding argument gives a $[0,1]$-valued function on a block of $3^d$ copies of $G_m$, equal to one on the central copy and zero on the outer boundary of the block, with energy at most $2^{d-1}3^d R_m^{-1}$. The reflected traces agree at the matched vertices on each internal interface.

Restrict this function to the cells $Q_v$ with $|v-w|_\infty\le1$ and extend it by zero to the remaining cells of $G_n$. On each interface leaving the block, both endpoint values are zero. Thus the extension introduces no additional energy and takes equal values at the endpoints of every intercell edge. This proves \eqref{eq:cutoff} with $C_d=2^{d-1}3^d$.
\end{proof}

Combining the energy decay estimate for the minimizing unit flows with the cutoff functions constructed above, we obtain the following multiscale estimate for the boundary measures.
\begin{lemma}[Multiscale boundary mass estimate]
\label{lem:mass}
There exists $C\in(0,\infty)$ such that for every $n\ge1$, $0\le j<n$, and $F\in\mathcal F_n$,
\begin{equation}\label{eq:mass}
		R_{n-j}^{1/p}\norm{b_{n,j,F}}_{\ell^q(V_j)}
		\le C2^{-j/q}R_n^{1/p}.
	\end{equation}
\end{lemma}
\begin{proof}
By symmetry, it suffices to consider $F=F_{n,1,-}$. Abbreviate $b=b_{n,j,F}$. The case $j=0$ is immediate, so assume $1\le j<n$.

Since $b(w)=0$ whenever $w_1\ne0$, it suffices to consider $w\in V_j$ with $w_1=0$. As $L\ge3$, the cutoff function $\varphi_w$ from Lemma~\ref{lem:cutoff} vanishes on the opposite face $F_{n,1,+}$. Let
\[
	H_w:=\{\{x,y\}\in E_n:\varphi_w(x)\ne\varphi_w(y)\}.
	\]
By \eqref{eq:ibp}, $b(w)\le\theta_{n,F}(\varphi_w) =\sum_{\{x,y\}\in H_w}J_n(x,y)(\varphi_w(x)-\varphi_w(y))$. Applying H\"older's inequality and \eqref{eq:cutoff} gives
\begin{equation}\label{e:onecellmass}
		R_{n-j}^{q/p}b(w)^q
		\lesssim\sum_{e\in H_w}|J_n(e)|^q, \quad \mbox{for all $w \in V_j$ with $w_1 = 0$}.
	\end{equation}
By Lemma~\ref{lem:cutoff}, every edge in $H_w$ is internal to a cell $Q_v$ with $|v-w|_\infty\le1$. Consequently, each edge of $G_n$ belongs to at most $3^d$ of the sets $H_w$. Moreover, for $w_1=0$, both endpoints of every edge in $H_w$ belong to $S_{n,j-1}$, since $2L^{n-j}\le L^{n-j+1}$. Summing \eqref{e:onecellmass} over $w\in V_j$ with $w_1=0$ and applying \eqref{eq:edecay} yields
\[
	R_{n-j}^{q/p}\sum_{w\in V_j}b(w)^q
	\lesssim 2^{-(j-1)}R_n^{q/p}.
	\]
Taking $q$th roots proves \eqref{eq:mass}.
\end{proof}
\section{Bulk-to-face disparity constant}
\label{sec:prelim}

The approach of Kusuoka and Zhou \cite[(1.8)--(1.9)]{KZ92} to Poincar\'e inequalities relies on estimating the difference between volume averages over neighboring cells in terms of the energy on their union. Our approach is to compare these volume averages indirectly, through suitable probability measures supported on the corresponding interface faces. This reduces the problem of comparing averages over neighboring cells to that of comparing a volume average and a boundary average within a single cell. This motivates the following definition.

\begin{definition}
\label{d:bulk-face}
For $n\ge1$, define the \textbf{bulk-to-face disparity constant} $T_n$ by
\begin{equation}\label{eq:T}
		T_n:=\max_{F\in\mathcal F_n}
		\sup_{\substack{f\in\mathbb R^{V_n}\\ f\text{ nonconstant}}}
		\frac{|\mu_n(f)-\theta_{n,F}(f)|}
		{R_n^{1/p}\mathcal{E}_n(f)^{1/p}},
		\qquad T_0:=0.
	\end{equation}
\end{definition}

Our objective is to show that the constants $T_n$ are uniformly bounded. The notion of bulk-to-face disparity combines features of the approach of Kusuoka and Zhou \cite{KZ92}, based on differences of volume averages, and that of Anttila, Eriksson-Bique and Shimizu \cite[Section~4.3]{AEBS}, based on averages weighted by minimizing flows.

The choice of the boundary measures $\theta_{n,F}$ arising from the minimizing unit flows is motivated by two considerations. First, the compatibility properties in Proposition~\ref{prop:input} allow us to compare boundary averages both within a cell and across interfaces between neighboring cells at the appropriate resistance scale. Second, their relation to the capacitary potentials allows us to control the distribution of their masses across scales, as in Lemma~\ref{lem:mass}. The latter property will be crucial in establishing a contracting recursive estimate for $T_n$.

For the subsequent induction, set
\[
H_n:=\max\{1,T_0,\ldots,T_n\}.
\]
Since $G_n$ is connected by Lemma~\ref{l:interfaces} and $\mu_n-\theta_{n,F}$ has total mass zero, the flow--energy duality (Lemma~\ref{lem:flow-duality}) implies that
\begin{equation} \label{e:Hnfinite}
H_n < \infty, \quad T_n< \infty, \quad \mbox{for all $n \ge 0$.}
\end{equation}

The following lemma controls the neighbor disparity constant of Kusuoka and Zhou \cite{KZ92} in terms of the bulk-to-face disparity constant introduced above.
\begin{lemma}[Control of neighbor disparity]
\label{lem:neighbors}
Let $0\le m<n$ and let $w,v\in V_{n-m}$ satisfy $\{w,v\}\in E_{n-m}$. Let $Q_w$ and $Q_v$ be the corresponding level-$(n-m)$ cells of $G_n$. Then
\begin{equation}\label{eq:neighbor}
 |f_{Q_w}-f_{Q_v}|\lesssim (1+T_m)R_m^{1/p}\mathcal{E}_{Q_w\cup Q_v}(f)^{1/p}, \quad \mbox{for all $f \in \mathbb{R}^{V_n}$}.
\end{equation}
\end{lemma}
\begin{proof}
Suppose $m\ge1$ and, after interchanging $w,v$ if necessary, $v=w+e_i$. Define the probability measures on $Q_w$ and $Q_v$, respectively, by
\[
 \theta^w=(\tau_w)_\#\theta_{m,F_{m,i,+}},\qquad
 \theta^v=(\tau_v)_\#\theta_{m,F_{m,i,-}}.
\]
By the triangle inequality,
\begin{equation}\label{e:neighbortri}
 |f_{Q_w}-f_{Q_v}|\le |f_{Q_w}-\theta^w(f)|+|\theta^w(f)-\theta^v(f)|+|\theta^v(f)-f_{Q_v}|.
\end{equation}
By \eqref{eq:T} and the graph isomorphisms from Lemma~\ref{l:interfaces}, the sum of the first and third terms in \eqref{e:neighbortri} is bounded by
\begin{equation}\label{e:neighborinternal}
 T_mR_m^{1/p}\bigl(\mathcal{E}_{Q_w}(f)^{1/p}+\mathcal{E}_{Q_v}(f)^{1/p}\bigr).
\end{equation}
Write $H_{wv}$ for the set of matching edges \eqref{e:interface}. By reflection compatibility in Proposition~\ref{prop:input}, the weights at the two endpoints of each edge of $H_{wv}$ agree. Therefore,
\begin{align}
 |\theta^w(f)-\theta^v(f)|
 &=\left|\sum_{z\in F_{m,i,+}}\theta_{m,F_{m,i,+}}(z)
 \bigl(f(L^mw+z)-f(L^mv+\sigma_{m,i}(z))\bigr)\right|\nonumber\\
 &\le \norm{\theta_{m,F_{m,i,+}}}_{\ell^q}\mathcal{E}_{H_{wv}}^{\rm edge}(f)^{1/p}
 \lesssim R_m^{1/p}\mathcal{E}_{H_{wv}}^{\rm edge}(f)^{1/p}.
 \label{e:neighborinterface}
\end{align}
Combining \eqref{e:neighbortri}--\eqref{e:neighborinterface} and using that the three edge sets are disjoint subsets of the edges internal to $Q_w\cup Q_v$ yields \eqref{eq:neighbor}. For $m=0$ this is the estimate on a single edge, with $T_0=0$ and $R_0=1$.
\end{proof}
For $0\le j\le n$, define the \textbf{averaging operator} $P_j:\mathbb R^{V_n}\to\mathbb R^{V_n}$ by
\begin{equation}\label{e:proj}
	P_jf(x):=f_{Q_w},\quad \mbox{for all $x\in Q_w, w\in V_j$.}
\end{equation}
Thus $P_j$ is the conditional expectation with respect to the partition into level-$j$ cells under $\mu_n$. In particular, $P_0f=\mu_n(f)$ and $P_nf=f$, so that
\begin{equation}\label{e:telescoping}
	f-P_jf=\sum_{h=j}^{n-1}(P_{h+1}f-P_hf),
	\qquad 0\le j<n.
\end{equation}

Following the strategy of Kusuoka and Zhou, we use the control of neighbor disparity in Lemma~\ref{lem:neighbors} to estimate the global Poincar\'e constant.

\begin{lemma}[Global Poincar\'e inequality via bulk-to-face disparity; cf.\ {\cite[Lemma~2.12 and Proposition~2.13]{KZ92}}]
\label{lem:prelim}
There exists $C\in(0,\infty)$ such that for every $n\ge1$ and $f\in\mathbb R^{V_n}$,
\begin{equation}\label{eq:prelim}
		\norm{f-\mu_n(f)}_{L^p(\mu_n)}
		\le C H_{n-1}R_n^{1/p}\mathcal{E}_n(f)^{1/p}.
	\end{equation}
\end{lemma}

\begin{proof}
Fix $0\le j<n$ and write $m=n-j-1$. Since the children of each level-$j$ cell $Q_w$ are indexed by the finite connected graph $G_1$, \eqref{eq:neighbor} and the triangle inequality yield
\[
	\max_{s,t\in S}|f_{Q_{ws}}-f_{Q_{wt}}|
	\lesssim (1+T_m)R_m^{1/p}
	\mathcal{E}_{Q_w}(f)^{1/p}.
	\]
Averaging over $t\in S$ gives
\begin{equation}\label{e:childincrement}
		|f_{Q_{ws}}-f_{Q_w}|
		\lesssim (1+T_m)R_m^{1/p}
		\mathcal{E}_{Q_w}(f)^{1/p}.
	\end{equation}
Consequently, using $1+T_m\le2H_{n-1}$, we obtain
\begin{align*}
		\norm{P_{j+1}f-P_jf}_{L^p(\mu_n)}^p
		&=M^{-(j+1)}
		\sum_{w\in V_j}\sum_{s\in S}
		|f_{Q_{ws}}-f_{Q_w}|^p\\
		&\stackrel{\eqref{e:childincrement}}{\lesssim} H_{n-1}^p M^{-j}R_m
		\sum_{w\in V_j}\mathcal{E}_{Q_w}(f)\lesssim H_{n-1}^p M^{-j}R_m\mathcal{E}_n(f).
	\end{align*}
By \eqref{e:telescoping}, the triangle inequality and the resistance scaling \eqref{eq:scale},
\begin{align*}
		\norm{f-\mu_n(f)}_{L^p(\mu_n)}
		&\lesssim H_{n-1}\mathcal{E}_n(f)^{1/p}
		\sum_{j=0}^{n-1}(M^{-j}R_{n-j-1})^{1/p}\\
		&\lesssim H_{n-1}R_n^{1/p}\mathcal{E}_n(f)^{1/p}
		\sum_{j=0}^{n-1}(M\rho)^{-j/p} \lesssim H_{n-1}R_n^{1/p}\mathcal{E}_n(f)^{1/p},
	\end{align*}
where the last inequality follows from $M\rho>1$ by \eqref{eq:strict}.
\end{proof}

The compatibility properties in Proposition~\ref{prop:input} allow us to construct flows between reference faces of different cells at the corresponding resistance scale.
\begin{lemma}[Transport between reference faces of coarse cells]
\label{lem:coarsetransport}
For every $j\ge0$, there exists $C_j\in(0,\infty)$ such that the following holds. Let $n>j$, put $m=n-j$, and fix $F_*\in\mathcal F_m$. For each $w\in V_j$, define a probability measure $\eta_w$ on $V_n$ supported on $Q_w$ by
\[
	\eta_w:=(\tau_w)_\#\theta_{m,F_*},
	\qquad \text{where $\tau_w$ is defined in \eqref{e:def-tau-w}.}
	\]
For every $(c_w)_{w\in V_j}\in\mathbb R^{V_j}$ satisfying $\sum_{w\in V_j}c_w=0$, there exists a flow $J$ on $G_n$ such that
\begin{equation}\label{e:coarse-transport-lemma}
		\diver J=\sum_{w\in V_j}c_w\eta_w,\qquad
		\norm{J}_q\le C_j R_m^{1/p}\sum_{w\in V_j}|c_w|.
	\end{equation}
\end{lemma}
\begin{proof}
The case $j=0$ is immediate, so assume $j\ge1$. We first construct flows between reference faces of neighboring cells. Suppose that $v=w+e_i$ and define
\[
 	\zeta_w:=(\tau_w)_\#\theta_{m,F_{m,i,+}},
 	\qquad
 	\zeta_v:=(\tau_v)_\#\theta_{m,F_{m,i,-}}.
 	\]
By \eqref{eq:basis}, there exist flows $J^{(1)}$ on $Q_w$ and $J^{(3)}$ on $Q_v$ satisfying
\[
 	\diver J^{(1)}=\eta_w-\zeta_w,\qquad
 	\diver J^{(3)}=\zeta_v-\eta_v,\qquad
 	\norm{J^{(1)}}_q+\norm{J^{(3)}}_q\lesssim R_m^{1/p}.
 	\]
Define a flow $J^{(2)}$ across the interface by
\[
 	J^{(2)}(\tau_w(z),\tau_v(\sigma_{m,i}(z)))
 	:=\theta_{m,F_{m,i,+}}(z),
 	\qquad z\in F_{m,i,+},
 	\]
extended by antisymmetry and by zero on all other edges. By \eqref{e:interface} and \eqref{eq:face-reflection}, we have $\diver J^{(2)}=\zeta_w-\zeta_v$, and \eqref{eq:face-lq} gives
\[
 	\norm{J^{(2)}}_q
 	=\norm{\theta_{m,F_{m,i,+}}}_{\ell^q(F_{m,i,+})}
 	\lesssim R_m^{1/p}.
 	\]
Extending the flows by zero to $G_n$ and setting $J_{wv}:=J^{(1)}+J^{(2)}+J^{(3)}$, we obtain
\begin{equation}\label{e:transportflow}
 		\diver J_{wv}=\eta_w-\eta_v,\qquad
 		\norm{J_{wv}}_q\lesssim R_m^{1/p}.
 	\end{equation}
Fix a spanning tree of $G_j$ with root $o$. For each $w\ne o$, send the signed amount $c_w$ along the tree path from $w$ to $o$. Since $\sum_w c_w=0$, the resulting flow $I$ satisfies
\begin{equation} \label{e:diver-I}
	 \diver I=c,\qquad
	 \norm{I}_1\le C_j\sum_{w\in V_j}|c_w|,
	 \end{equation}
where $C_j$ is the maximum length of a tree path from a vertex to $o$. Orient the edges of $G_j$ in the positive coordinate directions and denote the resulting set of oriented edges by $\vec E_j$. Define the flow $J: V_n \times V_n \to \mathbb{R}$ as
\[
 	J:=\sum_{(w,v)\in\vec E_j}I(w,v)J_{wv}.
 	\]
By \eqref{e:transportflow} and the antisymmetry of $I$,
\begin{align*}
 		\diver J  \stackrel{\eqref{e:transportflow}}{=}\sum_{(w,v)\in\vec E_j}I(w,v)(\eta_w-\eta_v) \stackrel{\eqref{eq:ibp}}{=}\sum_{w\in V_j}(\diver I)(w)\eta_w  		\stackrel{\eqref{e:diver-I}}{=}\sum_{w\in V_j}c_w\eta_w.
 	\end{align*}
Moreover, by the triangle inequality, \eqref{e:transportflow}, and \eqref{e:diver-I}
\begin{align*}
 		\norm{J}_q
 		&\le \sum_{(w,v)\in\vec E_j}
 		|I(w,v)|\norm{J_{wv}}_q \stackrel{\eqref{e:transportflow}}{\lesssim} R_m^{1/p}
 		\sum_{(w,v)\in\vec E_j}|I(w,v)|\stackrel{\eqref{e:diver-I}}{\le} C_j R_m^{1/p}\sum_{w\in V_j}|c_w|.
 	\end{align*}
This completes the proof of \eqref{e:coarse-transport-lemma}.
\end{proof}

\subsection{Uniform estimates on bulk-to-face disparity constants}
\label{sec:recursion}
\begin{theorem}
\label{thm:trace}
The constants $T_n$ in \eqref{eq:T} are uniformly bounded. In particular, there exists $C\in(0,\infty)$ such that for every $n\ge1$, $F\in\mathcal F_n$, and $f\in\mathbb R^{V_n}$,
\begin{equation}\label{eq:trace}
		|\mu_n(f)-\theta_{n,F}(f)|
		\le C R_n^{1/p}\mathcal{E}_n(f)^{1/p}.
	\end{equation}
\end{theorem}

\begin{proof}
By the flow--energy duality (Lemma~\ref{lem:flow-duality}) and \eqref{eq:T}, we have
\begin{equation}\label{e:Tdual}
		T_n=R_n^{-1/p}\max_{F\in\mathcal F_n}
		\min_{\diver J=\mu_n-\theta_{n,F}}\norm{J}_q.
	\end{equation}
Thus it suffices to construct, for each $F\in\mathcal F_n$, a flow with divergence $\mu_n-\theta_{n,F}$ and $\ell^q$-norm bounded by $CR_n^{1/p}$ uniformly in $n$ and $F$.

Our strategy is to decompose $G_n$ into level-$k$ cells, where $k\ge2$ is a fixed integer to be chosen later in the proof and $n>k$, and to construct the desired flow in three steps. Put $m=n-k$, so that each level-$k$ cell $Q_w$, $w\in V_k$, is a translated copy of $G_m$. Let $F_*\in\mathcal F_m$ be the face corresponding to $F\in\mathcal F_n$, i.e., having the same direction and sign as $F$. First, within each level-$k$ cell $Q_w$, we transport the mass of $\mu_n|_{Q_w}$ to the reference face $\tau_w(F_*)$ according to the probability measure $\eta_w$ defined in Lemma~\ref{lem:coarsetransport}. Second, using Lemma~\ref{lem:coarsetransport}, we redistribute the mass among the reference faces so that the total mass assigned to each cell $Q_w$ agrees with $\theta_{n,F}(Q_w)$. Finally, we correct the distribution within each cell to recover the prescribed boundary measure $\theta_{n,F}$, using the multiscale boundary mass estimate (Lemma~\ref{lem:mass}).

The $\ell^q$-norms of the flows constructed in the first and third steps, after normalization by $R_n^{1/p}$, are bounded by $H_{n-1}$ multiplied by coefficients that tend to zero as $k\to\infty$, whereas the normalized norm of the flow constructed in the second step is bounded independently of $H_{n-1}$. This allows us to choose $k$ sufficiently large, independently of $n$, to obtain a contracting recursive estimate for $T_n$, which in turn yields a uniform bound on $T_n$.

With the notation introduced above, abbreviate $\theta=\theta_{n,F}$. For each $w\in V_k$, set
\begin{equation}\label{e:abmass}
	a_w=\mu_n(Q_w)=M^{-k},\qquad
	b_w=\theta(Q_w)=b_{n,k,F}(w).
\end{equation}
Introduce two probability measures on $V_n$:
\begin{equation}\label{e:intermediate-measures}
	\alpha=\sum_{w\in V_k}a_w\eta_w,\qquad
	\gamma=\sum_{w\in V_k}b_w\eta_w.
\end{equation}
By construction, $\alpha(Q_w)=\mu_n(Q_w)$ and $\gamma(Q_w)=\theta(Q_w)$ for every $w\in V_k$. Moreover, $\gamma$ is supported on $F$. If $b_w>0$, the measures $b_w\eta_w$ and $\theta|_{Q_w}$ have the same total mass and are supported on the same face $\tau_w(F_*)$ of $Q_w$, but they need not coincide.

Corresponding to the three steps outlined above, we decompose
\begin{equation}\label{eq:decomp}
	\mu_n-\theta
	=(\mu_n-\alpha)+(\alpha-\gamma)+(\gamma-\theta).
\end{equation}
We construct flows $J_{\mu_n,\alpha}$, $J_{\alpha,\gamma}$ and $J_{\gamma,\theta}$ with divergences $\mu_n-\alpha$, $\alpha-\gamma$ and $\gamma-\theta$, respectively, corresponding to the three terms in \eqref{eq:decomp}. See Figure~\ref{fig:three-flows}. Throughout the proof, constants denoted by $C$ are independent of $k,n,F$, whereas constants denoted by $C_k$ may depend on $k$.

\begin{figure}[!htbp]
	\centering
\begin{tikzpicture}[x=0.86cm,y=0.86cm,>=Latex,font=\small]
	
	% Circle areas are proportional to the masses.
	\def\massscale{0.32}
	
	\foreach \panel/\shift in {0/0,1/4.45,2/8.9,3/13.35}{
		\begin{scope}[shift={(\shift,0)}]
			
			% Second-level Sierpinski carpet.
			\foreach \i in {0,1,2}{
				\foreach \j in {0,1,2}{
					\ifnum\numexpr\i+3*\j\relax=4\relax
					\else
					\foreach \a in {0,1,2}{
						\foreach \b in {0,1,2}{
							\ifnum\numexpr\a+3*\b\relax=4\relax
							\else
							\pgfmathsetmacro{\xx}{\i+(\a+0.5)/3}
							\pgfmathsetmacro{\yy}{\j+(\b+0.5)/3}
							\fill[black!9]
							({\xx-0.15},{\yy-0.15})
							rectangle ++(0.3,0.3);
							
							% Uniform volume measure.
							\ifnum\panel=0
							\fill[flowblue] (\xx,\yy)
							circle[radius={\massscale/8}];
							\fi
							\fi
						}
					}
					\draw[black!55] (\i,\j) rectangle ++(1,1);
					
					% Reference-face measure.
					% Masses (1/16,0,1/16) in each cell.
					\ifnum\panel=1
					\foreach \a in {0,1,2}{
						\ifnum\a=1
						\draw[flowblue,thin]
						({\i+(\a+0.5)/3},{\j+5/6})
						circle[radius=0.035];
						\else
						\fill[flowblue]
						({\i+(\a+0.5)/3},{\j+5/6})
						circle[radius={\massscale/4}];
						\fi
					}
					\fi
					\fi
				}
			}
			\draw[black!70] (0,0) rectangle (3,3);
			
			% Exact masses of gamma and theta for p=2.
			% The common denominator is 482.
			\ifnum\panel>1
			\foreach \a/\gm/\tm in {%
				0/88/98,%
				1/0/0,%
				2/88/78,%
				3/65/65,%
				4/0/0,%
				5/65/65,%
				6/88/78,%
				7/0/0,%
				8/88/98%
			}{
				\ifnum\panel=2
				\edef\massnumerator{\gm}%
				\def\masscolor{flowpurple}%
				\else
				\edef\massnumerator{\tm}%
				\def\masscolor{flowgreen}%
				\fi
				
				\pgfmathsetmacro{\xx}{(\a+0.5)/3}
				\pgfmathsetmacro{\rr}{
					\massscale*sqrt(\massnumerator/482)
				}
				
				\ifnum\massnumerator=0\relax
				\draw[\masscolor,thin]
				(\xx,{17/6}) circle[radius=0.035];
				\else
				\fill[\masscolor]
				(\xx,{17/6}) circle[radius=\rr];
				\fi
			}
			\fi
			
			% Panel headings and descriptions.
			\ifcase\panel
			\node at (1.5,3.48) {$\mu_n$};
			\node[align=center] at (1.5,-0.49)
			{Uniform\\volume};
			\or
			\node at (1.5,3.48) {$\alpha$};
			\node[align=center] at (1.5,-0.49)
			{Reference-face\\measure};
			\or
			\node at (1.5,3.48) {$\gamma$};
			\node[align=center] at (1.5,-0.49)
			{Redistributed\\measure};
			\or
			\node at (1.5,3.48) {$\theta$};
			\node[align=center] at (1.5,-0.49)
			{Boundary\\measure};
			\fi
			
		\end{scope}
	}
	
	% Arrows representing the three flows.
	\foreach \x/\name/\col in {%
		3.12/{J_{\mu_n,\alpha}}/flowblue,%
		7.57/{J_{\alpha,\gamma}}/flowpurple,%
		12.02/{J_{\gamma,\theta}}/flowgreen%
	}{%
		\draw[->,very thick,\col]
		(\x,1.5)--++(1.22,0);
		\node[\col,font=\footnotesize]
		at ({\x+0.61},1.85) {$\name$};
	} 
\end{tikzpicture} 
\caption{The three flows $J_{\mu_n,\alpha}$, $J_{\alpha,\gamma}$ and $J_{\gamma,\theta}$ in the proof of Theorem~\ref{thm:trace}, illustrated on the standard Sierpi\'nski carpet with $p=2$, $n=2$ and $k=1$. The reference face of each cell is its top face. The areas of the filled circles are proportional to the masses of the respective measures, computed exactly, while hollow circles indicate vertices on the reference faces carrying zero mass. Although $\gamma$ and $\theta$ assign the same total mass to each level-$k$ cell, their distributions within the two outer cells differ, necessitating the correction flow $J_{\gamma,\theta}$.}  \label{fig:three-flows}
\end{figure}
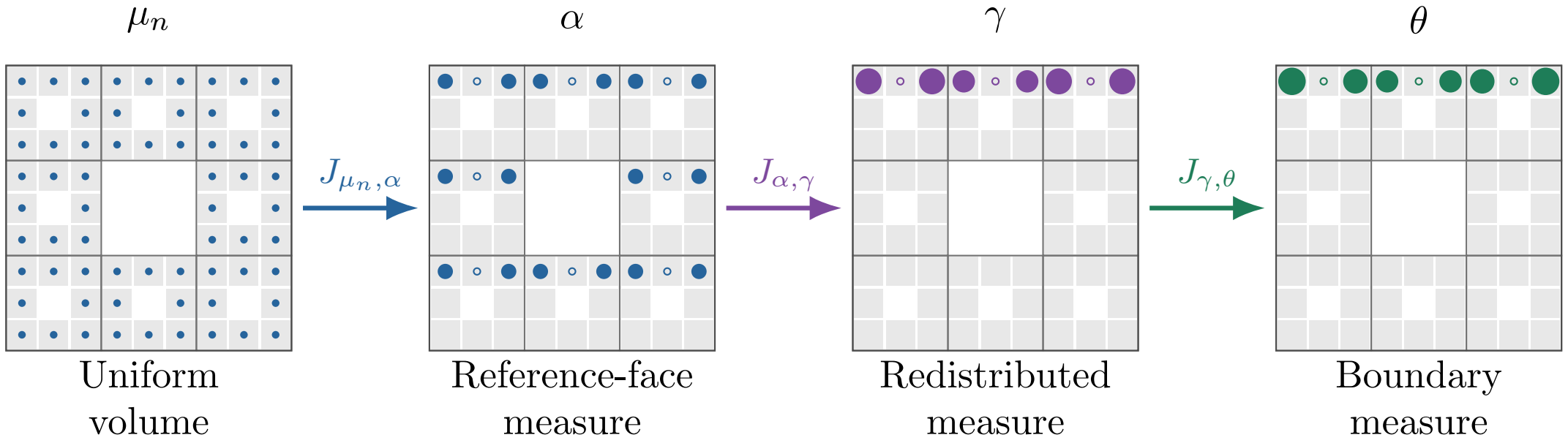

\noindent\emph{Step 1: Construction of $J_{\mu_n,\alpha}$.} By \eqref{e:abmass} and \eqref{e:intermediate-measures},
\begin{equation}\label{e:voldiv}
	\mu_n-\alpha=\sum_{w\in V_k}a_w(\mu_{Q_w}-\eta_w).
\end{equation}
By \eqref{e:Tdual} at level $m$ and the isomorphism $\tau_w$, there exists a flow $J_w$ on $Q_w$ satisfying
\[
\diver J_w=\mu_{Q_w}-\eta_w,\qquad
\norm{J_w}_q\le T_m R_m^{1/p}.
\]
Extending each $J_w$ by zero to $G_n$, we define the flow $J_{\mu_n,\alpha}$ on $G_n$ as $J_{\mu_n,\alpha}:=\sum_{w\in V_k}a_wJ_w$. By \eqref{e:voldiv}, $\diver J_{\mu_n,\alpha}=\mu_n-\alpha$. Since the flows $J_w$ have disjoint edge supports and $a_w=M^{-k}$, we obtain
\begin{align}
	\norm{J_{\mu_n,\alpha}}_q^q
	&=M^{-kq}\sum_{w\in V_k}\norm{J_w}_q^q\nonumber\le M^{-kq/p}T_m^qR_m^{q/p}.
	\label{e:volenergy}
\end{align}
Taking the $q$th root and using \eqref{eq:scale}, we obtain
\begin{equation}\label{eq:collect}
	\norm{J_{\mu_n,\alpha}}_q
	\le M^{-k/p}T_mR_m^{1/p}
	\le C(M\rho)^{-k/p}T_mR_n^{1/p}.
\end{equation}
\noindent\emph{Step 2: Construction of $J_{\alpha,\gamma}$.} Set $c_w=a_w-b_w$ for $w\in V_k$. Since $(a_w)_{w\in V_k}$ and $(b_w)_{w\in V_k}$ are probability vectors, we have $\sum_w c_w=0$ and $\sum_w|c_w|\le2$. By \eqref{e:intermediate-measures},
\begin{equation}\label{eq:coarse}
	\alpha-\gamma=\sum_{w\in V_k}c_w\eta_w.
\end{equation}
Applying Lemma~\ref{lem:coarsetransport} with $j=k$, we obtain a flow $J_{\alpha,\gamma}$ on $G_n$ with divergence $\alpha-\gamma$ satisfying
\begin{equation}\label{eq:transport}
	\norm{J_{\alpha,\gamma}}_q
	\le C_k R_m^{1/p}\sum_{w\in V_k}|c_w|
	\le C_k'R_n^{1/p},
\end{equation}
where the last inequality follows from $\sum_w|c_w|\le2$ and \eqref{eq:scale}.

\noindent\emph{Step 3: Construction of $J_{\gamma,\theta}$.} Introduce the probability measure
\begin{equation}\label{e:theta-spread}
	\widehat\theta=\sum_{w\in V_k}b_w\mu_{Q_w},
	\qquad \widehat\theta(f)=\theta(P_kf).
\end{equation}
We estimate the two terms in the decomposition
\[
\gamma-\theta
=(\gamma-\widehat\theta)+(\widehat\theta-\theta)
\]
separately. By symmetry, we may assume that $F=F_{n,1,-}$. Recall from \eqref{e:slab} that $S_{n,k}$ is the union of the level-$k$ cells meeting $F$. Thus for every $k\le j\le n$, we have
\begin{equation}\label{e:slab-energy}
	\sum_{\substack{w\in V_j\\Q_w\cap F\ne\emptyset}}
	\mathcal E_{Q_w}(f)
	\le \mathcal E_{S_{n,k}}(f).
\end{equation}
By the definition of $T_m$, H\"older's inequality, and Lemma~\ref{lem:mass}
\begin{align} \label{e:backbound}
	|\gamma(f)-\widehat\theta(f)|
	&\le \sum_{w\in V_k}b_w
	|\eta_w(f)-\mu_{Q_w}(f)| \stackrel{\eqref{eq:T}}{\le} T_mR_m^{1/p}
	\sum_{w\in V_k}b_w\mathcal E_{Q_w}(f)^{1/p} \nonumber \\
	&\le T_mR_m^{1/p}
	\norm{b}_{\ell^q(V_k)}  \mathcal{E}_{S_{n,k}}(f)^{1/p} \quad \mbox{(by H\"older's inequality and \eqref{e:slab-energy})} \nonumber \\
	&\le  C2^{-k/q}T_mR_n^{1/p}
	\mathcal E_{S_{n,k}}(f)^{1/p} \quad \mbox{(by Lemma \ref{lem:mass}  at level $k$)}.
\end{align}

To estimate $\widehat\theta-\theta$, we use \eqref{e:theta-spread} and the telescoping identity \eqref{e:telescoping} to obtain
\begin{equation}\label{e:trace-telescope}
	\widehat\theta(f)-\theta(f)
	=\sum_{j=k}^{n-1}\theta(P_jf-P_{j+1}f).
\end{equation}
For $k\le j<n$ and $w\in V_j$, applying \eqref{e:childincrement} and \eqref{eq:scale} gives
\begin{equation}\label{e:traceinc}
	\max_{x\in Q_w}|P_{j+1}f(x)-P_jf(x)|
	\le CH_{n-1}R_{n-j}^{1/p}
	\mathcal E_{Q_w}(f)^{1/p}.
\end{equation}
Consequently, by \eqref{e:slab-energy}, H\"older's inequality, and Lemma \ref{lem:mass}, we obtain
\begin{align*}
	|\theta(P_jf-P_{j+1}f)|
	&\le \sum_{w\in V_j}\theta(Q_w)
	\max_{x\in Q_w}|P_jf(x)-P_{j+1}f(x)| \\
	 &\stackrel{\eqref{e:traceinc}}{\le} CH_{n-1}R_{n-j}^{1/p}
	\sum_{w\in V_j}b_{n,j,F}(w)
	\mathcal E_{Q_w}(f)^{1/p}\\
	&\le CH_{n-1}R_{n-j}^{1/p}
	\norm{b_{n,j,F}}_{\ell^q(V_j)}
	  \mathcal{E}_{S_{n,k}}(f)^{1/p} \quad \mbox{(by \eqref{e:slab-energy} and H\"older's inequality)}\\
	&\le C2^{-j/q}H_{n-1}R_n^{1/p}
 \mathcal{E}_{S_{n,k}}(f)^{1/p} \quad \mbox{(by  Lemma~\ref{lem:mass}).}
\end{align*}
Substituting this estimate into \eqref{e:trace-telescope} gives
\begin{align}
	|\widehat\theta(f)-\theta(f)| \le CH_{n-1}R_n^{1/p}
 \mathcal{E}_{S_{n,k}}(f)^{1/p}
	\sum_{j=k}^{n-1}2^{-j/q}\le C2^{-k/q}H_{n-1}R_n^{1/p}
	 \mathcal{E}_{S_{n,k}}(f)^{1/p}.
	\label{eq:fine}
\end{align}
Combining \eqref{e:backbound} and \eqref{eq:fine}, and using $T_m\le H_{n-1}$, we obtain
\[
|\gamma(f)-\theta(f)|
\le C2^{-k/q}H_{n-1}R_n^{1/p}
\mathcal{E}_{S_{n,k}}(f)^{1/p}.
\]
Since $\gamma-\theta$ has total mass zero on each level-$k$ cell, it has total mass zero on each connected component of $S_{n,k}$. Since the $p$-energy is the sum of the component energies, the dual norm on the slab is the $\ell^q$-norm of the component dual norms. Applying flow--energy duality (Lemma~\ref{lem:flow-duality}) to each connected component of $S_{n,k}$ and extending the resulting flow by zero to $G_n$, we obtain a flow $J_{\gamma,\theta}$ on $G_n$ with divergence $\gamma-\theta$ satisfying
\begin{equation}\label{e:corrbound}
	\norm{J_{\gamma,\theta}}_q
	\le C2^{-k/q}H_{n-1}R_n^{1/p}.
\end{equation}

Moreover, since $\mathcal E_{S_{n,k}}(f)\le\mathcal E_n(f)$, we have
\begin{equation}\label{e:mismatch}
	\sup_{\mathcal E_n(f)\le1}
	\left|\theta(f)-
	\sum_{w\in V_k}\theta(Q_w)\eta_w(f)\right|
	\le C2^{-k/q}H_{n-1}R_n^{1/p}.
\end{equation}
This is the estimate replacing exact compatibility between different levels.

\noindent\emph{Step 4: Closing the recursion.} Set $J=J_{\mu_n,\alpha}+J_{\alpha,\gamma}+J_{\gamma,\theta}.$ By \eqref{eq:decomp}, we have $\diver J=\mu_n-\theta$. Combining \eqref{eq:collect}, \eqref{eq:transport} and \eqref{e:corrbound} with the triangle inequality and using $T_m\le H_{n-1}$, we obtain
\[
\norm{J}_q
\le \bigl(C_k+C((M\rho)^{-k/p}+2^{-k/q})H_{n-1}\bigr)
R_n^{1/p}.
\]
By \eqref{e:Tdual}, this yields
\begin{equation}\label{eq:recurrence}
	T_n\le C_k+C\bigl((M\rho)^{-k/p}+2^{-k/q}\bigr)H_{n-1},
	\qquad n>k.
\end{equation}
Since $M\rho>1$ by \eqref{eq:strict}, we may choose $k\ge2$ sufficiently large so that
\[
C\bigl((M\rho)^{-k/p}+2^{-k/q}\bigr)\le\frac12.
\]
For this choice of $k$, by \eqref{eq:recurrence} we have
\[
T_n\le C_k+\frac12 H_{n-1}
\le\max\{2C_k,H_{n-1}\},\qquad n>k.
\]
By the definition of $H_n$ and induction,
\begin{equation}\label{e:uniformH}
	H_n\le\max\{2C_k,H_k\}<\infty,\qquad n>k.
\end{equation}
This proves the uniform boundedness of $T_n$ and hence \eqref{eq:trace}.
\end{proof}

\begin{remark}[Comparison with earlier approaches to Poincar\'e inequalities]
\label{r:compatibility}
Our approach combines ideas from Kusuoka--Zhou \cite{KZ92} and Anttila--Eriksson--Bique--Shimizu \cite{AEBS}. Kusuoka and Zhou work with volume averages and reduce the Poincar\'e inequality to the control of disparities between averages on neighboring cells. 	Anttila, Eriksson--Bique and Shimizu instead use averages weighted by the boundary fluxes of minimizing flows. 	The exact multiplicative structure of these flows across scales \cite[Corollary~4.17]{AEBS} ensures the compatibility of the associated averaging operators  \cite[Lemma~4.26]{AEBS}. This compatibility, together with the energy estimate \cite[Theorem~4.31]{AEBS}, allows them to control the increments of these averages and establish the Poincar\'e inequality.

In our approach, we retain the volume averages of Kusuoka  and Zhou but compare them with averages determined by the boundary measures of minimizing flows. We use the replacement-flow construction of Anttila--Eriksson--Bique \cite{AEB} to transport mass between the reference faces of cells. The main difficulty in adapting the approach of \cite{AEBS} to our setting is the absence of an exact multiplicative structure for the minimizing flows across scales. Such a structure would imply $\gamma=\theta$ in the proof of Theorem~\ref{thm:trace}, rendering the construction of the third flow in Step~3 unnecessary. However, as illustrated in Figure~\ref{fig:three-flows}, this identity fails even for $p=2$ on the standard Sierpi\'nski carpet. 	Thus, the exact compatibility of minimizing flows underlying the approach of \cite{AEBS} is not available in our setting. The principal new ingredient of our proof is Step~3, where we control the discrepancy $\gamma-\theta$ by a telescoping argument involving volume averages at successive scales. The multiscale boundary mass estimate (Lemma~\ref{lem:mass}) ensures geometric decay of the successive terms in this argument. The resulting estimate \eqref{e:mismatch} serves as a quantitative substitute for exact multiplicativity and enables us to obtain the contracting recursive estimate \eqref{eq:recurrence}.

The approach of  \cite{MS} is rather different. Following Bonk--Kleiner \cite{BK05} and Bourdon--Kleiner \cite{BK13}, they first obtain Loewner-type modulus lower bounds between connected sets from those between balls \cite[Theorem~3.2]{MS}. They then adapt an argument of Heinonen--Koskela \cite[Proof of Theorem~5.12]{HK98} to derive the Poincar\'e inequality from these modulus estimates \cite[Theorem~4.2]{MS}. An advantage of their approach is that it makes little use of self-similarity, but its applicability is restricted to sufficiently large values of $p$, more precisely, to the regime $d_f-\beta<1$. The present approach instead exploits the self-similar structure of the approximating graphs and the decay of minimizing flows near the boundary.
\end{remark}
\subsection{Proof of the Poincar\'e inequality}

Having established the uniform bound on the bulk-to-face disparity constants in Theorem~\ref{thm:trace}, we now prove our main result.
\begin{proof}[Proof of Theorem~\ref{thm:main}]
The global Poincar\'e inequality \eqref{eq:global} 	follows immediately from Lemma~\ref{lem:prelim} and Theorem~\ref{thm:trace}.

The proof of \eqref{eq:local} from \eqref{eq:global} 	follows the argument in the proof of 	\cite[Proposition~10.31]{MS}. 	Fix $x\in V_n$ and $r\ge1$, and put $m=\min\{n,\lfloor\log_L r\rfloor\}$. Let $\mathcal U$ be the collection of level-$(n-m)$ cells meeting $B:=B(x,r)$ and let $U$ be their union.  By \cite[Proposition~6.11]{AEB}, we have
\begin{equation}\label{e:diam}
		\operatorname{diam}(G_m)
		\le 4\operatorname{diam}(G_1)L^m.
	\end{equation}
By Lemma~\ref{l:interfaces} and \eqref{e:diam}, 	there are uniformly boundedly many such cells, their indices induce a connected subgraph of 	$G_{n-m}$, and
\begin{equation}\label{e:ballcover}
		B\subset U\subset B(x,Ar)
	\end{equation}
for some uniform constant $A\ge1$.

Fix $Q_*\in\mathcal U$. By \eqref{eq:neighbor}, Theorem~\ref{thm:trace}, and chaining along the connected graph of cell indices, we have
\[
	|f_Q-f_{Q_*}|^p\lesssim R_m\mathcal E_U(f),
	\qquad Q\in\mathcal U.
	\]
Applying \eqref{eq:global} in each cell and using Jensen's inequality, we obtain
\begin{align*}
		\sum_{y\in B}|f(y)-f_B|^p		&\lesssim\sum_{y\in U}|f(y)-f_{Q_*}|^p\\
		&\lesssim\sum_{Q\in\mathcal U}		\left(\sum_{y\in Q}|f(y)-f_Q|^p +M^m|f_Q-f_{Q_*}|^p\right)\\
		&\lesssim M^mR_m\mathcal E_U(f)\lesssim r^\beta\mathcal E_{B(x,Ar)}(f),
	\end{align*}
where the last inequality follows from \eqref{eq:scale}, \eqref{e:ballcover}, and	$M^mR_m\asymp L^{m\beta}\le r^\beta$.
\end{proof}

\begin{remark}[Conductive homogeneity]
\label{rem:conductive-homogeneity}
Every GSC equipped with the self-similar measure with equal weights is $p$-conductively homogeneous in the sense of \cite{Kig23} for every $p\in(1,\infty)$. Indeed, as in the proof of \cite[Theorem~C.28]{MSlong}, we take the covering system consisting of pairs of face-adjacent cells, which is admissible by non-diagonality. The required estimates on the neighbor disparity and conductance constants follow from Theorem~\ref{thm:trace} and Lemmas~\ref{lem:neighbors} and~\ref{lem:cutoff}. This extends \cite[Theorem~C.28]{MSlong} to all GSCs, without the restriction $p>\dim_{\rm ARC}(K)$ in \cite[Theorem~3.33]{Kig23}.
\end{remark}
\section{Sobolev spaces on generalized Sierpi\'nski carpets}
\label{sec:sobolev}

In this section, we apply the estimates obtained above to extend part of the construction of $(1,p)$-Sobolev spaces of Kigami, Shimizu and the author \cite{Kig23, Shi24,MS} to all generalized Sierpi\'nski carpets and all $p\in(1,\infty)$.

Let $K$ be the generalized Sierpi\'nski carpet associated with $S$, equipped with the Euclidean metric and the uniform self-similar probability measure $\mu$. Recall that $\mu$ is $d_f$-Ahlfors regular, where $d_f=\log M/\log L$. For $w\in V_n$, write $F_w(x):=L^{-n}(w+x)$ and let $K_w=F_w(K)$ denote the corresponding level-$n$ cell of $K$. In particular, $F_s=\psi_s$ for $s\in S$. We have $\mu(K_w)=M^{-n}$, and distinct cells of the same level intersect in sets of $\mu$-measure zero.

Following \cite[Definition~2.8 and Theorem~2.21]{Shi24}, we define the averaging operator $M_n :L^p(K,\mu)  \to \mathbb{R}^{V_n}$  and normalized discrete energies $\mathscr{E}_n: L^p(K,\mu) \to [0,\infty)$ by
\begin{equation}\label{e:normalized-energy}
M_nf(w):=\frac{1}{\mu(K_w)}\int_{K_w}f\,d\mu, \quad	\mathscr E_n(f):=\rho^n\mathcal E_n(M_nf),
\end{equation}
where $\rho$ is the resistance scaling factor in \eqref{eq:scale}. Recall that $\rho=L^{\beta-d_f}$.

\begin{proposition}[Weak monotonicity; cf. {\cite[Lemma~2.12 and Proposition~5.2]{KZ92}}]
\label{prop:weak-monotonicity}
There exists $C\ge1$ such that for every $f\in L^p(K,\mu)$ and $1\le j<n$,
\begin{equation}\label{e:weak-monotonicity}
		\mathscr E_j(f)\le C\mathscr E_n(f).
	\end{equation}
In particular,
\begin{equation}\label{e:energy-comparability}
		\sup_{n\ge1}\mathscr E_n(f)
		\asymp\limsup_{n\to\infty}\mathscr E_n(f)
		\asymp\liminf_{n\to\infty}\mathscr E_n(f), \quad \mbox{for all $f \in L^p(K,\mu)$}.
	\end{equation}
\end{proposition}
\begin{proof}
The proof of \cite[Lemma~2.12 and Proposition~5.2]{KZ92} extends verbatim to our setting using the estimate on neighbor disparities provided by Lemma~\ref{lem:neighbors} and Theorem~\ref{thm:trace}, together with the resistance scaling estimate \eqref{eq:scale}. The comparability \eqref{e:energy-comparability} follows immediately from \eqref{e:weak-monotonicity}.
\end{proof}

Following \cite[Theorem~2.21]{Shi24} and \cite[Lemma~3.13]{Kig23}, we define the $(1,p)$-Sobolev space
\begin{equation}\label{e:sobolev-space}
	\mathcal F_p
	:=\left\{f\in L^p(K,\mu):
	\sup_{n\ge1}\mathscr E_n(f)<\infty\right\},
\end{equation}
equipped with the seminorm and norm
\[
|f|_{\mathcal F_p}
:=\left(\sup_{n\ge1}\mathscr E_n(f)\right)^{1/p},
\qquad
\norm{f}_{\mathcal F_p}
:=\norm{f}_{L^p(\mu)}+|f|_{\mathcal F_p}.
\]

\begin{theorem}
\label{thm:sobolev}
The space $(\mathcal F_p,\norm{\cdot}_{\mathcal F_p})$ is a reflexive separable Banach space. Moreover, there exists a functional $\mathcal E_p^0:\mathcal F_p\to[0,\infty)$ satisfying the following properties:
\begin{enumerate}[(i)]
\item $\mathcal E_p^0(\cdot)^{1/p}$ is a seminorm on $\mathcal F_p$ satisfying $\mathcal E_p^0(f)^{1/p}\asymp |f|_{\mathcal F_p}$ for all $f\in\mathcal F_p$.

\item $\mathcal E_p^0$ satisfies the $p$-Clarkson inequalities: for every $f,g\in\mathcal F_p$,
\begin{align}\label{e:clarkson}
		\begin{cases}
			\mathcal{E}_{p}^{0}(f+g)^{1/(p-1)}
			+\mathcal{E}_{p}^{0}(f-g)^{1/(p-1)}
			\le 2\bigl(\mathcal{E}_{p}^{0}(f)
			+\mathcal{E}_{p}^{0}(g)\bigr)^{1/(p-1)}
			\quad &\text{if }1<p\le2,\\[1ex]
			\mathcal{E}_{p}^{0}(f+g)+\mathcal{E}_{p}^{0}(f-g)
			\le 2\bigl(\mathcal{E}_{p}^{0}(f)^{1/(p-1)}
			+\mathcal{E}_{p}^{0}(g)^{1/(p-1)}\bigr)^{p-1}
			\quad &\text{if }2\le p<\infty.
		\end{cases}
	\end{align}

\item For every $1$-Lipschitz function $\varphi:\R\to\R$ and $f\in\mathcal F_p$, we have $\varphi\circ f\in\mathcal F_p$ and
\[
		\mathcal E_p^0(\varphi\circ f)
		\le \mathcal E_p^0(f).
		\]

\item $\mathcal F_p\cap L^\infty(K,\mu)$ is an algebra.

\item The extension of $\mathcal E_p^0$ to $L^p(K,\mu)$, defined by setting $\mathcal E_p^0(f)=\infty$ for $f\in L^p(K,\mu)\setminus\mathcal F_p$, is lower semicontinuous with respect to the $L^p$-norm.
\item For every symmetry $T$ of the unit cube and $f\in\mathcal F_p$, we have $f\circ T\in\mathcal F_p$ and
\[
		\mathcal E_p^0(f\circ T)=\mathcal E_p^0(f).
		\]
\end{enumerate}
\end{theorem}

\begin{proof}
By the separability of $L^p(K,\mu)$ and \cite[Proposition~6.19]{MSlong}, there exists a subsequential $\Gamma$-limit $\mathcal E_p^0$ of $(\mathscr E_n)_{n\ge1}$ with respect to the strong topology of $L^p(K,\mu)$. Using the weak monotonicity established in Proposition~\ref{prop:weak-monotonicity}, the proofs of \cite[Theorem~6.17(i)--(iii) and Theorem~6.22]{MSlong} apply without change. The invariance under the symmetries of the unit cube follows from the corresponding invariance of $\mathscr E_n$ and \cite[Theorem~6.22(v)]{MSlong}.
\end{proof}

The cutoff functions constructed in Lemma~\ref{lem:cutoff} allow us to establish density of $\mathcal F_p$ in $L^p(K,\mu)$.
\begin{proposition}[Cutoff functions]
\label{prop:sobolev-cutoff}
There exists $C\ge1$ such that for every $j\ge1$ and $w\in V_j$, there exists $\psi_w\in\mathcal F_p$ with $0\le\psi_w\le1$ $\mu$-a.e., satisfying
\begin{equation}\label{e:sobolev-cutoff}
	\psi_w=1\quad\text{$\mu$-a.e.\ on }K_w,
\qquad
\psi_w=0\quad\text{$\mu$-a.e.\ on }
K\setminus
\bigcup_{\substack{v\in V_j\\|v-w|_\infty\le1}}K_v, \quad 	|\psi_w|_{\mathcal F_p}^p\le C\rho^j.
	\end{equation}
In particular, $\mathcal F_p$ is dense in $L^p(K,\mu)$.
\end{proposition}
\begin{proof}
Fix $j\ge1$ and $w\in V_j$. For $n>j$, let $h_n\in L^p(K,\mu)$ be constant on each level-$n$ cell, with $M_nh_n$ equal to the cutoff function constructed in Lemma~\ref{lem:cutoff}. By Lemma~\ref{lem:cutoff} and \eqref{eq:scale},
\[
	\mathscr E_n(h_n)
	\lesssim \rho^n R_{n-j}^{-1}
	\lesssim \rho^j.
	\]
Since $0\le h_n\le1$, a subsequence converges weakly in $L^p(K,\mu)$ to a function $\psi_w$ with $0 \le \psi_w \le 1$  and the desired pointwise equalities in \eqref{e:sobolev-cutoff}. As in the proof of \cite[Proposition~6.21]{MSlong}, weak monotonicity gives
\[
	\mathscr E_\ell(\psi_w)
	=\lim_{n\to\infty}\mathscr E_\ell(h_n)
	\lesssim \rho^j,\quad \mbox{ for each $\ell\ge1$},
	\]
where the equality follows from the weak continuity of $M_\ell:L^p(K,\mu)\to\R^{V_\ell}$ into the finite-dimensional space $\R^{V_\ell}$. This proves \eqref{e:sobolev-cutoff}.

By the Lipschitz contractivity in Theorem~\ref{thm:sobolev}, $\mathcal F_p$ is closed under finite maxima; see also \cite[Proposition~6.26(i)]{MSlong}. Given a nonnegative $f\in C(K)$, choose $x_w\in K_w$ for each $w\in V_j$ and set $f_j:=\max_{w\in V_j}f(x_w)\psi_w$. Then $f_j\in\mathcal F_p$ and the properties of $\psi_w$ imply that $f_j\to f$ in $L^\infty(K,\mu)$ by uniform continuity of $f$. Since constants belong to $\mathcal F_p$ and $C(K)$ is dense in $L^p(K,\mu)$, the desired density follows.
\end{proof}

\begin{remark}
Unlike \cite[Proposition~6.21]{MSlong}, Proposition~\ref{prop:sobolev-cutoff} does not establish the existence of continuous 	representatives of the cutoff functions. 	Although the preceding argument shows that every continuous function can be approximated in $L^\infty(K,\mu)$ by functions in $\mathcal F_p$, it does not establish the density of $\mathcal F_p\cap C(K)$ in either $C(K)$ or	$\mathcal F_p$ with respect to their respective	norms. Establishing these regularity properties	requires further arguments based on Harnack inequality pursued in \textsection \ref{ss:regular}.
\end{remark}

\subsection{Regularity of the Sobolev space}
\label{ss:regular}

We now establish the regularity of $\mathcal F_p$ by combining the estimates obtained above with the recent results of Eriksson--Bique \cite{EB26} and Yang \cite{Yang26}. This allows us to apply the general construction in \cite[Section~6]{MSlong}.

We first record some standard geometric estimates for the approximating graphs, with constants independent of the scale.
\begin{lemma}[Uniform geometric estimates]
\label{lem:uniform-geometry}
There exists $C \ge 1$ such that for all $n \in \mathbb{N}$, we have
\begin{equation}\label{e:metric-comparison}
		d_{G_n}(x,y)\asymp |x-y|_1,
		\quad \mbox{for all $x,y\in V_n$,}
	\end{equation}
and
\begin{equation}\label{e:uniform-volume}
		|B_{G_n}(x,r)|\asymp r^{d_f},
		\quad \mbox{for all $x\in V_n, 1\le r\le L^n$.}
	\end{equation}
\end{lemma}

\begin{proof}
The lower bound in \eqref{e:metric-comparison} is immediate from the definition of $E_n$. For the upper bound, choose the smallest $m\in\{0,\ldots,n\}$ such that $|x-y|_\infty<L^m$. The level-$(n-m)$ cells containing $x$ and $y$ have indices differing by at most one in each coordinate. By \cite[Theorem~2.6]{Kaj10}, these indices can be joined in $G_{n-m}$ by a path of length at most $d$. Combining Lemma~\ref{l:interfaces} with \eqref{e:diam} gives
\[
	d_{G_n}(x,y)\lesssim L^m\lesssim |x-y|_1.
	\]
The volume estimate \eqref{e:uniform-volume} then follows from the $d_f$-Ahlfors regularity of $\mu$ and the fact that every level-$n$ cell has measure $M^{-n}$ and diameter comparable to $L^{-n}$.
\end{proof}

The following lemma is an analogue of \cite[Theorem~5.4]{MS}. Unlike the proof in \cite{MS}, which relies on Loewner-type lower bounds for combinatorial modulus, our approach relies crucially on the recent breakthrough of Eriksson--Bique \cite{EB26}, which allows us to derive the cutoff Sobolev inequality from the Poincar\'e inequality and capacity upper bounds. The elliptic Harnack inequality then follows by adapting standard arguments from the $p=2$ case to general $p\in(1,\infty)$, as in \cite{Yang26}. This approach avoids the   restriction on $p$ in \cite{MS}.
\begin{lemma}[Uniform elliptic Harnack inequality]
\label{lem:uniform-ehi}
There exist $C,A\ge1$ such that, for every $n\ge1$, $x\in V_n$, $r\ge1$, and every nonnegative function $h:V_n\to\R$ that is $p$-harmonic on	$B_{G_n}(x,Ar)$, we have
\[
	\sup_{B_{G_n}(x,r)}h \le C\inf_{B_{G_n}(x,r)}h.
	\]
\end{lemma}

\begin{proof}
By Lemma~\ref{lem:uniform-geometry}, the graphs $G_n$ satisfy volume doubling uniformly in $n$. Moreover, they satisfy the uniform $p$-Poincar\'e inequality \eqref{eq:local}.  We first establish the uniform capacity upper bound
\begin{equation}\label{e:discrete-capacity}
		\operatorname{Cap}_p^{G_n}
		\bigl(B(x,r),V_n\setminus B(x,2r)\bigr)
		\lesssim r^{d_f-\beta},
		\qquad x\in V_n,\quad r\ge1,
	\end{equation}
where $B(x,r):=B_{G_n}(x,r)$ and $\operatorname{Cap}_p^{G_n}$ denotes the $p$-capacity associated with $\mathcal E_n$. If $B(x,2r)=V_n$, the estimate is trivial. For sufficiently large $r$, choose $1\le m<n$ such that $L^m\asymp r$, with a sufficiently small upper comparison constant. By \eqref{e:metric-comparison}, the ball $B(x,r)$ meets boundedly many level-$(n-m)$ cells, and the corresponding cutoff functions constructed in Lemma~\ref{lem:cutoff} vanish outside $B(x,2r)$. Their maximum is admissible for the capacity in \eqref{e:discrete-capacity}, and its energy is bounded by a constant times
\[
	R_m^{-1}\asymp L^{m(d_f-\beta)}
	\asymp r^{d_f-\beta}.
	\]
For bounded $r$, the estimate follows from the uniform bound on vertex degrees and \eqref{e:uniform-volume}.

Let $X_n$ be the cable system associated with $G_n$, equipped with the path metric, length measure $\lambda_n$ and the $p$-energy
\[
	\mathcal E_{X_n}(u)
	:=\sum_{e\in E_n}\int_e|u'|^p\,d\lambda_n.
	\]
Define the scale function
\[
	\Psi(r):=
	\begin{cases}
		r^p,&0\le r\le1,\\
		r^\beta,&r>1.
	\end{cases}
	\]
The cable systems $X_n$ satisfy volume doubling uniformly in $n$. The discrete Poincar\'e inequality \eqref{eq:local} and the capacity upper bound \eqref{e:discrete-capacity} imply their cable system counterparts $\mathrm{PI}_p(\Psi)$ and $\mathrm{Cap}_p(\Psi)$, respectively, in the sense of \cite[Section~2.3]{EB26}, with constants independent of $n$. This follows by adapting the arguments of \cite[Propositions~3.5--3.6]{BB04} to general $p$.

By \cite[Theorem~3.3 and Lemma~2.13]{EB26}, the cable systems satisfy the cutoff Sobolev inequality uniformly in $n$. The elliptic Harnack inequality on $X_n$ then follows from the local argument in the proof of \cite[Theorem~2.3]{Yang26}, with constants independent of $n$.

Finally, linear interpolation along the cables preserves $p$-harmonicity, as follows directly from the Euler--Lagrange equations.  The desired discrete Harnack inequality follows by adapting \cite[Lemma~2.4 and Corollary~2.5]{BB04}.
\end{proof}

Having established the uniform elliptic Harnack inequality, the proof of regularity follows the general approach developed in \cite{MSlong}. The remaining step is to verify the existence of uniformly H\"older continuous cutoff functions.

\begin{theorem}[Regularity]
\label{thm:regularity}
The space $\mathcal F_p\cap C(K)$ is dense in $C(K)$ with respect to the uniform norm and dense in $\mathcal F_p$ with respect to $\norm{\cdot}_{\mathcal F_p}$.
\end{theorem}

\begin{proof}
We verify Assumption~6.15 of \cite{MSlong}. By Lemma~\ref{lem:uniform-geometry} and the cell decomposition in Lemma~\ref{l:interfaces}, the graphs $(G_n)_{n\ge1}$, equipped with the natural projections
\[
	\pi_{n,j}(x)=\lfloor L^{-(n-j)}x\rfloor,
	\]
are $L$-scaled and $L$-compatible with $(K,|\cdot|)$ in the sense of \cite[Definitions~6.3--6.4]{MSlong}. Assign each point of $K$ its lexicographically first address for a fixed ordering of $S$, so that the level-$n$ prefixes give nested Borel partitions agreeing with the cells up to $\mu$-null sets. Choosing $z_*\in K\cap(0,1)^d$ and $p_n(w)=L^{-n}(w+z_*)$, the partition element indexed by $w$ contains $B_K(p_n(w),cL^{-n})$ for any fixed 	$0<c<\operatorname{dist}(z_*,\partial Q)$. 	The condition $\mathrm{U\text{-}PI}_p(\beta)$ is precisely \eqref{eq:local}. It remains to verify $\mathrm{U\text{-}CF}_p(\vartheta,\beta)$	in \cite[Definition~6.11]{MSlong} for some $\vartheta\in(0,1]$.

By Lemma~\ref{lem:slab} and reflection symmetry, with $\alpha=\log 2/\log L$, we have
\[
	u_n(x)\lesssim
	\left(\frac{x_1+1}{L^n}\right)^\alpha,
	\qquad
	1-u_n(x)\lesssim
	\left(\frac{L^n-x_1}{L^n}\right)^\alpha.
	\]
Combining these boundary estimates with the standard oscillation reduction argument based on Lemma~\ref{lem:uniform-ehi}	(cf.\ \cite[Corollary~5.3]{MSlong}), we obtain
\begin{equation}\label{e:holder-potentials}
		|u_n(x)-u_n(y)|
		\lesssim
		\left(\frac{d_{G_n}(x,y)}{L^n}\right)^\vartheta,
		\qquad x,y\in V_n,
	\end{equation}
for some $\vartheta\in(0,1]$ independent of $n$. Indeed, writing $s=d_{G_n}(x,y)$ and $D=\min\{x_1,L^n-1-x_1\}$, the boundary estimates give the desired bound when $D\le4s$. Otherwise, $u_n$ is $p$-harmonic on $B_{G_n}(x,D/2)$, on which its oscillation is bounded by $C(D/L^n)^\alpha$. The interior H\"older estimate therefore gives
\[
	|u_n(x)-u_n(y)|
	\lesssim
	\left(\frac{s}{D}\right)^\eta
	\left(\frac{D}{L^n}\right)^\alpha
	\le
	\left(\frac{s}{L^n}\right)^{\min\{\alpha,\eta\}}
	\]
for some uniform $\eta>0$.

Since the cutoff functions $\varphi_w$ in Lemma~\ref{lem:cutoff} are constructed from reflected copies of $u_{n-j}$ by taking minima, \eqref{e:holder-potentials} and \eqref{e:metric-comparison} imply
\begin{equation}\label{e:cell-holder-cutoff}
		|\varphi_w(y)-\varphi_w(z)|
		\lesssim
		\left(\frac{d_{G_n}(y,z)}{L^{n-j}}\right)^\vartheta,
		\qquad y,z\in V_n,
	\end{equation}
whenever $y$ and $z$ belong to the same level-$j$ cell. Since a shortest path of length less than $L^{n-j}$ meets at most $2^d$ level-$j$ cells and $\varphi_w$	takes equal values at the endpoints of intercell edges, the general case follows by the triangle inequality along a chain of distinct cells visited by the path.

Since taking maxima preserves a common H\"older continuity exponent, the cutoff functions constructed in the proof of \eqref{e:discrete-capacity} satisfy $\mathrm{U\text{-}CF}_p(\vartheta,\beta)$ by \eqref{e:cell-holder-cutoff}.  Thus Assumption~6.15 of \cite{MSlong} holds,	and the assertion follows from \cite[Theorem~6.17(iv)--(v)]{MSlong}.
\end{proof}
\subsection{Construction of a self-similar $p$-energy}
\label{sec:self-similar-energy}

The construction of a self-similar $p$-energy follows the approach of \cite{MSlong}, but is simplified by our choice of approximating graphs. Unlike the graphs used in \cite{MSlong}, our graphs involve only face adjacency, so that the endpoints of each intercell edge are related by reflection across the common face. Consequently, the intercell contribution to the discrete energy of a folded function vanishes identically. This allows us to work directly with discrete energies, avoiding the use of Korevaar--Schoen energies and the separate treatment of diagonally adjacent cells in \cite[Proposition~10.13]{MSlong}.

\begin{theorem}[Self-similar $p$-energy]
\label{thm:self-similar-energy}
There exists a functional 	$\mathcal E_p:\mathcal F_p\to[0,\infty)$ satisfying all the properties of 	Theorem~\ref{thm:sobolev}\textup{(i)--(vi)}. Moreover, for every $f\in\mathcal F_p$ and $s\in S$, 	we have $f\circ F_s\in\mathcal F_p$, and
\begin{equation}\label{e:self-similar-energy}
		\mathcal E_p(f)
		=\rho\sum_{s\in S}\mathcal E_p(f\circ F_s),
		\quad \mbox{for all $f\in\mathcal F_p$.}
	\end{equation}
\end{theorem}

\begin{proof}
In view of \cite[Theorem~8.12]{MSlong} and Theorem~\ref{thm:sobolev}, it suffices to verify the pre-self-similarity estimate
\begin{equation}\label{e:pre-self-similarity}
		|f|_{\mathcal F_p}^p
		\asymp\rho^j\sum_{w\in V_j}
		|f\circ F_w|_{\mathcal F_p}^p,
		\quad \mbox{for all $f\in\mathcal F_p,\quad j\ge1$,}
	\end{equation}
with comparison constants independent of $j,f$. We adapt the proof of \cite[Proposition~10.13]{MSlong}, working directly with discrete energies rather than Korevaar--Schoen energies.

For $n>j$, let $I_{n,j}$ denote the set of edges of $G_n$ joining distinct level-$j$ cells. By Lemma~\ref{l:interfaces} and the self-similarity of $\mu$, we have
\begin{equation}\label{e:energy-decomposition}
		\mathscr E_n(f)
		=\rho^j\sum_{w\in V_j}
		\mathscr E_{n-j}(f\circ F_w)
		+\rho^n\mathcal E_{I_{n,j}}^{\rm edge}(M_nf).
	\end{equation}
By \eqref{e:energy-comparability}, this immediately yields one inequality in \eqref{e:pre-self-similarity} and, in particular, $f\circ F_w\in\mathcal F_p$. For the reverse inequality, it suffices to show that
\begin{equation}\label{e:vanishing-interface-energy}
		\lim_{n\to\infty}
		\rho^n\mathcal E_{I_{n,j}}^{\rm edge}(M_nf)=0,
		\qquad f\in\mathcal F_p,\quad j\ge1.
	\end{equation}
By Theorem~\ref{thm:regularity} and the fact that $(\rho^n\mathcal E_{I_{n,j}}^{\rm edge}(M_n\cdot))^{1/p}$ is a seminorm bounded above by $|\cdot|_{\mathcal F_p}$, it suffices to consider $f\in\mathcal F_p\cap C(K)$.

Let $P_v:K\to K_v$ denote the folding map defined by coordinate reflections, as in \cite[Definition~10.14]{MSlong}, and set $\Xi_v f=f\circ P_v$. The main simplification in our setting is that, by \eqref{e:interface}, the cell averages of $\Xi_v f$ agree at the endpoints of every edge in $I_{n,j}$. Thus
\[
	\mathscr E_n(\Xi_v f)
	=M^j\rho^j\mathscr E_{n-j}(f\circ F_v),
	\qquad n>j,
	\]
which, by weak monotonicity, implies $\Xi_v f\in\mathcal F_p\cap C(K)$. This replaces the folding estimate in \cite[Lemma~10.16]{MSlong}.

Fix $\{v,w\}\in E_j$ and let $I_n(v,w)$ denote the edges joining $Q_v$ and $Q_w$. Set $g=f-\Xi_v f$, so that $g|_{K_v}=0$ and
\[
	\mathcal E_{I_n(v,w)}^{\rm edge}(M_nf)
	=\mathcal E_{I_n(v,w)}^{\rm edge}(M_ng).
	\]
The proof of \cite[Lemma~10.17]{MSlong} applies without change, yielding a sequence $(g_k)_{k\ge1}$ in $\mathcal F_p\cap C(K)$ converging to $g$ in $\mathcal F_p$ and satisfying $\operatorname{supp}(g_k)\cap K_v=\varnothing$. For each fixed $k$, $\mathcal E_{I_n(v,w)}^{\rm edge}(M_ng_k)=0$ for all sufficiently large $n$. Hence
\[
	\limsup_{n\to\infty}
	\left(\rho^n\mathcal E_{I_n(v,w)}^{\rm edge}(M_nf)\right)^{1/p}
	\le |g-g_k|_{\mathcal F_p}.
	\]
Letting $k\to\infty$ and summing over $\{v,w\}\in E_j$ yields \eqref{e:vanishing-interface-energy}. Combining this with \eqref{e:energy-decomposition} and \eqref{e:energy-comparability} establishes \eqref{e:pre-self-similarity}. Applying \cite[Theorem~8.12]{MSlong} to the energy $\mathcal E_p^0$ in Theorem~\ref{thm:sobolev} completes the proof.
\end{proof}
By Remark~\ref{rem:conductive-homogeneity} and \cite[Theorem~3.30]{Kig23}, the scaling factor $\sigma(p)$ in Kigami's construction coincides with $\rho(p)$, and hence our Sobolev space $\mathcal F_p$ coincides with Kigami's space $\mathcal W^p$, with equivalent norms. Theorem~\ref{thm:regularity} therefore answers \cite[Section~6.3, Problem~1]{Kig23} affirmatively for all GSCs.
\subsection{Energy measures, Poincar\'e inequality and capacity upper bounds}

By Theorems~\ref{thm:sobolev}, \ref{thm:regularity} and \ref{thm:self-similar-energy}, the $p$-energy $(\mathcal E_p,\mathcal F_p)$ satisfies conditions (E1)--(E5) of \cite{Sas26}. Strong locality follows directly from the self-similarity identity \eqref{e:self-similar-energy} and the fact that constants have zero energy, as in the proof of \cite[Theorem~2.23(6)]{Shi24}; see also \cite[Section~4.1]{Hin13} for the $p=2$ case.

By \cite[Theorem~2.4]{Sas26}, there exists a unique family of \textbf{$p$-energy measures} $\{\Gamma_p\langle f\rangle:f\in\mathcal F_p\}$ associated with $(\mathcal E_p,\mathcal F_p)$. Moreover, by self-similarity of $\mathcal E_p$ and the uniqueness assertion in that theorem,
\begin{equation}\label{e:self-similar-energy-measure}
	\Gamma_p\langle f\rangle
	=\rho^j\sum_{w\in V_j}
	(F_w)_*\Gamma_p\langle f\circ F_w\rangle,
	\qquad f\in\mathcal F_p,\quad j\ge1.
\end{equation}
Indeed, the family on the right-hand side satisfies (M1) by self-similarity of $\mathcal E_p$, (M2) by locality on each $F_w^{-1}(A)$ for each Borel set $A$, and (M3) by Minkowski's inequality. The identity now follows from \cite[Theorem~3.1]{Sas26}, applied in both directions. We record some fundamental properties of these energy measures from \cite{Sas26}.
\begin{enumerate}[(i)]
\item For every $f\in\mathcal F_p$, $\Gamma_p\langle f\rangle$ is a finite Radon measure on $K$ satisfying
\[
	\Gamma_p\langle f\rangle(K)=\mathcal E_p(f).
	\]

\item For every Borel set $A\subseteq K$, the functional
\[
	f\mapsto\Gamma_p\langle f\rangle(A)^{1/p}
	\]
is a seminorm on $\mathcal F_p$ satisfying the $p$-Clarkson inequalities.

\item If $f,g\in\mathcal F_p\cap C(K)$ and $f-g$ is constant on a Borel set $A\subseteq K$, then
\[
	\Gamma_p\langle f\rangle(A)
	=\Gamma_p\langle g\rangle(A).
	\]

\item For every $f,g\in\mathcal F_p$, the formula
\[
	\Gamma_p\langle f;g\rangle(A)
	:=\frac1p\left.\frac{d}{dt}
	\Gamma_p\langle f+tg\rangle(A)\right|_{t=0}
	\]
defines a finite signed Borel measure. The map $g\mapsto\Gamma_p\langle f;g\rangle$ is linear and $\Gamma_p\langle f;f\rangle=\Gamma_p\langle f\rangle$.

\item (Chain rule.) For $f,g\in\mathcal F_p\cap C(K)$ and $\varphi\in C^1(\R)$, we have
\[
	\begin{aligned}
		d\Gamma_p\langle \varphi\circ f;g\rangle
		&=|\varphi'\circ f|^{p-2}
		(\varphi'\circ f)\,d\Gamma_p\langle f;g\rangle,\\
		d\Gamma_p\langle g;\varphi\circ f\rangle
		&=(\varphi'\circ f)\,d\Gamma_p\langle g;f\rangle.
	\end{aligned}
	\]
In particular,
\[
	d\Gamma_p\langle\varphi\circ f\rangle
	=|\varphi'\circ f|^p\,d\Gamma_p\langle f\rangle.
	\]

\item (Leibniz rule.) For $f,g,h\in\mathcal F_p\cap C(K)$, we have
\[
	d\Gamma_p\langle f;gh\rangle
	=g\,d\Gamma_p\langle f;h\rangle
	+h\,d\Gamma_p\langle f;g\rangle.
	\]
\end{enumerate}
The following result establishes the continuum counterparts of our discrete Poincar\'e inequality and capacity upper bound, extending \cite[Theorem~1.5]{MS} to all generalized Sierpi\'nski carpets and for all $p \in (1,\infty)$.
\begin{theorem}[Poincar\'e inequality and capacity upper bound]
\label{thm:continuum-pi-cap}
There exist constants $C,A\ge1$ such that the following hold.
\begin{enumerate}[(i)]
\item For every $f\in\mathcal F_p$, $x\in K$ and $r>0$,
\begin{equation}\label{e:continuum-pi}
			\int_{B(x,r)}|f-f_{B(x,r)}|^p\,d\mu	\le Cr^\beta \Gamma_p\langle f\rangle(B(x,Ar)).
		\end{equation}

\item For every $x\in K$ and $r>0$, there exists $\psi\in\mathcal F_p\cap C(K)$ with $0\le\psi\le1$, $\psi|_{B(x,r)}=1$, $\operatorname{supp}\psi\subseteq B(x,2r)$, and
\begin{equation}\label{e:continuum-cap}
			\mathcal E_p(\psi) \le C\frac{\mu(B(x,r))}{r^\beta}.
		\end{equation}
\end{enumerate}
\end{theorem}

\begin{proof}
For an open set $U\subseteq K$, write $V_n(U):=\{w\in V_n:K_w\cap U\ne\varnothing\}$. Since the hypotheses of \cite[Lemma~6.25]{MSlong} were verified in the proof of Theorem~\ref{thm:regularity}, we have
\[
	\int_{B(x,r)}|f-f_{B(x,r)}|^p\,d\mu \lesssim r^\beta\liminf_{n\to\infty}
	\rho^n\mathcal E_{V_n(B(x,A_0r))}(M_nf)
	\]
for some uniform constant $A_0\ge1$.  Choose $j\ge1$ such that $L^{-j}\le r$. By the cell decomposition (Lemma~\ref{l:interfaces}), the vanishing of intercell energies \eqref{e:vanishing-interface-energy}, and  Theorem~\ref{thm:self-similar-energy}, we obtain
\[
\limsup_{n\to\infty} \rho^n\mathcal E_{V_n(B(x,A_0r))}(M_nf)\lesssim \rho^j\sum_{w\in V_j(B(x,A_0r))}	 \mathcal E_p(f\circ F_w)\le \Gamma_p\langle f\rangle(B(x,Ar)),
	\]
where the last inequality follows from \eqref{e:self-similar-energy-measure} upon choosing $A>A_0+\operatorname{diam}(K)$. This proves \eqref{e:continuum-pi}.

The capacity upper bound \eqref{e:continuum-cap} follows directly from \cite[Proposition~6.21]{MSlong}, Theorem~\ref{thm:self-similar-energy} and the $d_f$-Ahlfors regularity of $\mu$. If $B(x,2r)=K$, we take $\psi=1$.
\end{proof}

\begin{remark}
\label{r:conseq-gsc}
The preceding results also allow us to extend two further results of \cite{MS} to all generalized Sierpi\'nski carpets.
\begin{enumerate}[(i)]
\item The identification of $\mathcal F_p$ with the Korevaar--Schoen space in \cite[Theorem~1.4]{MS} holds in our setting. More precisely,
\[
		\mathcal E_p(f)
		\asymp
		\liminf_{r\downarrow0}r^{-\beta}J_{p,r}(f)
		\asymp
		\sup_{r>0}r^{-\beta}J_{p,r}(f),
		\]
where
\[
		J_{p,r}(f):=
	\int_K 	\frac{1}{\mu(B(x,r))}\int_{B(x,r)}
		|f(x)-f(y)|^p\,d\mu(y)\,d\mu(x).
		\]
The proof of \cite[Theorem~7.1]{MS} applies in our setting. Likewise, the localized comparison between Korevaar--Schoen energies and energy measures in \cite[Proposition~8.22]{MS} follows from  \eqref{e:continuum-pi} and the self-similarity 	of the energy measures.

\item The conclusions of \cite[Theorem~1.7]{MS} concerning the attainment of the Ahlfors regular	conformal dimension also hold for all generalized Sierpi\'nski carpets. Indeed, the combinatorial Loewner property established in \cite{AEB}, together with Theorem~\ref{thm:continuum-pi-cap} and the	localized comparison in {\rm(i)}, allows us	to apply the arguments in \cite[Section~9]{MS}.	In particular, if $p=\dim_{\rm ARC}(K)$ and $\nu$ is a measure attaining the Ahlfors regular  conformal dimension, then there exists $h\in\mathcal F_p\cap C(K)$ such that
\[
		\nu\asymp\Gamma_p\langle h\rangle.
		\]
Moreover, the identification of $\mathcal F_p$ with 		the Newtonian Sobolev space associated with any attaining metric and measure, with comparable norms, seminorms and energy measures, in \cite[Theorem~1.7(i)]{MS} extends to all generalized Sierpi\'nski carpets. Here we use the fact that $\rho(p)=1$, or equivalently $\beta(p)=d_f$, when $p=\dim_{\rm ARC}(K)$, which follows from the modulus estimates in \cite{AEB}.
\end{enumerate}
\end{remark}
\subsection{Self-similar Dirichlet forms and sub-Gaussian heat kernel estimates}
\label{sec:dirichlet-form}

In the case $p=2$, the preceding results provide an alternative analytic construction of a diffusion on generalized Sierpi\'nski carpets satisfying the sub-Gaussian heat kernel estimates of Barlow and Bass \cite{BB99}. The key ingredient is the recent resolution of the resistance conjecture by Eriksson--Bique \cite{EB26}, which allows us to deduce heat kernel estimates from the Poincar\'e inequality and the capacity upper bound.

We briefly recall some terminology from Dirichlet form theory and refer to \cite{FOT} for further background. A symmetric \textbf{Dirichlet form} on $L^2(K,\mu)$ is a densely defined, nonnegative, symmetric bilinear form $(\mathcal E,\mathcal F)$ such that $\mathcal F$ is complete with respect to the norm
\[
\bigl(\mathcal E(f,f)+\norm{f}_{L^2(\mu)}^2\bigr)^{1/2}
\]
and $\mathcal E$ satisfies the \emph{Markov property}: for every $f\in\mathcal F$, the function $\widetilde f=(0\vee f)\wedge1$ belongs to $\mathcal F$ and satisfies $\mathcal E(\widetilde f,\widetilde f)\le\mathcal E(f,f)$. The form is called \emph{regular} if $\mathcal F\cap C(K)$ is dense in $C(K)$ with respect to the uniform norm and dense in $\mathcal F$ with respect to the above norm. A regular Dirichlet form is called \emph{strongly local} if $\mathcal E(f,g)=0$ whenever $f,g\in\mathcal F\cap C(K)$ and $f$ is constant on a neighborhood of $\operatorname{supp}g$.

Associated with a symmetric Dirichlet form is a strongly continuous symmetric Markov semigroup $(P_t)_{t>0}$ on $L^2(K,\mu)$. A family of nonnegative Borel functions $p_t:K\times K\to[0,\infty)$, $t>0$, is called a \textbf{heat kernel} of $(\mathcal E,\mathcal F)$ if
\[
P_tf(x)=\int_K p_t(x,y)f(y)\,d\mu(y),
\qquad \text{for $\mu$-a.e.\ }x\in K,
\]
for every $t>0$ and $f\in L^2(K,\mu)$. A strongly local regular Dirichlet form gives rise to a symmetric diffusion process whose transition semigroup is associated with $(P_t)_{t>0}$; see \cite[Chapters~4 and~7]{FOT}.

\begin{theorem}
\label{thm:dirichlet-form}
Let $K$ be a generalized Sierpi\'nski carpet and set $\rho_2:=\rho(2)$. There exists a strongly local, regular symmetric Dirichlet form $(\mathcal E_2,\mathcal F_2)$ on $L^2(K,\mu)$ satisfying the self-similarity identity
\[
\mathcal E_2(f,g)
=\rho_2\sum_{s\in S}
\mathcal E_2(f\circ F_s,g\circ F_s),
\qquad f,g\in\mathcal F_2.
\]
The associated diffusion is conservative and admits a jointly continuous heat kernel satisfying the following sub-Gaussian estimates:
\begin{equation}\label{e:subgaussian-hke}
	\begin{aligned}
		c_1t^{-d_f/\beta}
		\exp\left(
		-c_2\left(\frac{|x-y|^\beta}{t}\right)^{
			1/(\beta-1)}
		\right)
		&\le p_t(x,y)\\
		&\le c_3t^{-d_f/\beta}
		\exp\left(
		-c_4\left(\frac{|x-y|^\beta}{t}\right)^{
			1/(\beta-1)}
		\right),
	\end{aligned}
\end{equation}
for all $x,y\in K$ and $0<t\le1$, where $c_1,c_2,c_3,c_4$ are positive constants and
\[
\beta=\frac{\log(M\rho_2)}{\log L}.
\]
\end{theorem}

\begin{proof}
For $p=2$, the Clarkson inequalities reduce to the parallelogram identity. Hence, by Theorem~\ref{thm:self-similar-energy}, $\mathcal E_2$ is a quadratic form and polarization defines the associated symmetric bilinear form. Closedness and the Markov property follow from Theorems~\ref{thm:sobolev} and \ref{thm:self-similar-energy}, regularity follows from Theorem~\ref{thm:regularity}, and strong locality follows from the self-similarity identity \eqref{e:self-similar-energy}, as noted above. Self-similarity of the bilinear form follows by polarization, and conservativeness follows from $1\in\mathcal F_2$ and $\mathcal E_2(1)=0$. By \eqref{eq:strict}, we have $\beta\ge2$ when $p=2$.

By \cite[Corollary~7.9]{Sas26}, the energy measure $\Gamma_2\langle f\rangle$ coincides with the energy measure of the Dirichlet form (with the normalization $\Gamma_2\langle f\rangle(K)=\mathcal E_2(f,f)$). Since $\mu$ is Ahlfors regular, it satisfies volume doubling. Moreover, Theorem~\ref{thm:continuum-pi-cap} shows that $(K,|\cdot|,\mu,\mathcal E_2,\mathcal F_2)$ satisfies the Poincar\'e inequality $\mathrm{PI}_2(\beta)$ and the capacity upper bound $\mathrm{Cap}_2(\beta)$ in the sense of \cite[Section~1.1]{EB26}.

By \cite[Theorem~1.1]{EB26}, the associated heat kernel satisfies the sub-Gaussian upper bound and the near-diagonal lower bound at scale $r^\beta$. The full off-diagonal lower bound follows from the chain condition on $(K,|\cdot|)$ (see \cite[Section~2]{BB99}) by the standard chaining argument used in \cite[Corollary~6.11]{GT12}. The parabolic Harnack inequality also ensures the existence of a jointly continuous version of the heat kernel. Finally, the $d_f$-Ahlfors regularity of $\mu$ yields the prefactor $t^{-d_f/\beta}$ in \eqref{e:subgaussian-hke}.
\end{proof}
\begin{remark}[Identification with the Barlow--Bass Dirichlet form]
\label{rem:uniqueness}
The Dirichlet form constructed in Theorem~\ref{thm:dirichlet-form} coincides, up to a positive multiplicative constant, with the Dirichlet form associated with the diffusion of Barlow and Bass \cite{BB99}, by the uniqueness theorem of Barlow, Bass, Kumagai and Teplyaev \cite[Theorem~1.2]{BBKT}. To apply their result, we need to verify invariance under the local symmetries of the carpet in the sense of \cite[Definition~2.15]{BBKT}. This follows from the folding argument used in the proof of Theorem~\ref{thm:self-similar-energy}, together with self-similarity and invariance under the symmetries of the cube, as in the proof of \cite[Theorem~3.2]{BBKT} for the Kusuoka--Zhou Dirichlet form. More precisely, if $w\in V_j$ and $P_w:K\to K_w$ is the folding map, then $f\circ P_w\in\mathcal F_2$ for every $f\in\mathcal F_2$, and
\[
	M^{-j}\mathcal E_2(f\circ P_w)
	=\rho(2)^j\mathcal E_2(f\circ F_w).
	\]
The right-hand side is invariant under isometries between cells of the same level, with the functions transported by the corresponding isometries. Summing over $w\in V_j$ and using self-similarity verifies the remaining conditions in \cite[Definition~2.15]{BBKT}. Thus our construction yields the canonical Brownian motion on the GSC, up to a deterministic linear time change.
\end{remark}
\noindent \textbf{Acknowledgments.} The author benefited from many fruitful discussions with the authors of \cite{AEBS}. In particular, the author thanks Ryosuke Shimizu for explaining their proof of the Poincar\'e inequality and Riku Anttila for suggesting that a flow-based approach might be effective in establishing Poincar\'e inequalities on GSCs. Sylvester Eriksson-Bique's resolution of the resistance conjecture \cite{EB26} provided fresh impetus to pursue this problem.

\noindent \textbf{Statement of AI Use.} Large language models  were used to assist with literature searches, generate figures, polish the exposition, and explore simplifications of some arguments. The author carefully checked the AI-generated suggestions before incorporating them into the manuscript.

\noindent Department of Mathematics, University of British Columbia, Vancouver, BC V6T 1Z2, Canada\\ \textit{Email:} \href{mailto:mathav@math.ubc.ca}{\texttt{mathav@math.ubc.ca}}
\end{document}